\documentclass[11pt,a4paper,reqno]{amsart}
\usepackage[utf8]{inputenc}
\usepackage{aliascnt}
\usepackage{amsmath,amsfonts,amssymb,amsthm,mathrsfs}
\usepackage{indentfirst,enumitem,array,needspace}
\usepackage{xcolor}
\usepackage[hidelinks]{hyperref}
\usepackage[all]{hypcap}

\setlist[enumerate]{label=\textup{(\roman*)},leftmargin=2.2em,itemsep=2pt,topsep=4pt}
\hypersetup{pdftitle={Pseudo-effective thresholds and sharp adjoint nonvanishing for foliated surfaces},
 pdfauthor={Zhiming Guo, Bokai Hu, Xin L\"u},
 pdfsubject={Pseudo-effective thresholds and sharp adjoint nonvanishing for foliated surfaces}}

\theoremstyle{plain}
\newtheorem{maintheorem}{Theorem}

\newtheorem{theorem}{Theorem}[section]

\newaliascnt{lemma}{theorem}
\newtheorem{lemma}[lemma]{Lemma}
\aliascntresetthe{lemma}

\newaliascnt{proposition}{theorem}
\newtheorem{proposition}[proposition]{Proposition}
\aliascntresetthe{proposition}

\newaliascnt{corollary}{theorem}
\newtheorem{corollary}[corollary]{Corollary}
\aliascntresetthe{corollary}

\theoremstyle{definition}
\newaliascnt{definition}{theorem}
\newtheorem{definition}[definition]{Definition}
\aliascntresetthe{definition}

\newaliascnt{example}{theorem}

\aliascntresetthe{example}

\theoremstyle{remark}
\newaliascnt{remark}{theorem}

\aliascntresetthe{remark}

\numberwithin{equation}{section}

\newcommand{\F}{\mathcal F}
\newcommand{\G}{\mathcal G}
\newcommand{\Hh}{\mathcal H}
\newcommand{\QQ}{\mathbb Q}
\newcommand{\ZZ}{\mathbb Z}

\newcommand{\RR}{\mathbb R}
\newcommand{\PP}{\mathbb P}
\newcommand{\CC}{\mathbb C}
\newcommand{\OO}{\mathcal O}
\DeclareMathOperator{\vol}{vol}

\DeclareMathOperator{\Supp}{Supp}
\DeclareMathOperator{\Exc}{Exc}
\DeclareMathOperator{\tang}{tang}
\DeclareMathOperator{\Sing}{Sing}
\DeclareMathOperator{\Kod}{Kod}
\DeclareMathOperator{\lcm}{lcm}

\begin{document}

\title[Thresholds and sharp adjoint nonvanishing]{Pseudo-effective thresholds and sharp
adjoint nonvanishing for foliated surfaces}

\author{Zhiming Guo}
\address{Shanghai Center for Mathematical Sciences,
 Fudan University, Shanghai 200438, China}
\email{z\_guo@fudan.edu.cn}

\author{Bokai Hu}
\address{School of Mathematical Sciences, Key Laboratory of MEA
 (Ministry of Education) \& Shanghai Key Laboratory of PMMP,
 East China Normal University, Shanghai 200241, China}
\email{52280155002@stu.ecnu.edu.cn}

\author{Xin L\"u}
\address{School of Mathematical Sciences, Key Laboratory of MEA
 (Ministry of Education) \& Shanghai Key Laboratory of PMMP,
 East China Normal University, Shanghai 200241, China}
\email{xlv@math.ecnu.edu.cn}

\thanks{This work is supported by the National Natural Science Foundation of China,
 Scientific Research Innovation Capability Support Project for Young Faculty
 (No. SRICSPYF-ZY2025161), Shanghai Pilot Program for Basic Research
 (No. TQ20240202), Science and Technology Commission of Shanghai Municipality
 (No. 22DZ2229014).}

\date{}

\begin{abstract}
We prove that if $(X,\F)$ is a complex foliated surface of adjoint
general type with canonical singularities, then $|K_X+jK_{\F}|$ is
nonempty for some $1\le j\le12$ and the pseudo-effective threshold
is at least $1/12$. For $0<t<1/12$, we give a lower bound for
\mbox{$\vol(K_{\F}+tK_X)$} depending only on $t$.
A single example shows that all three bounds are sharp.
\end{abstract}
\maketitle

\section{Introduction}\label{sec:intro}

We work over the complex number field $\CC$.
The main purpose of this paper is to establish sharp bounds for
nonvanishing and volumes of adjoint divisors on foliated surfaces.

Let $(X,\F)$ be a foliated surface, where $X$ is a smooth projective
surface and $\F$ is given by a saturated invertible subsheaf
$T_{\F}\subset T_X$. We assume that $\F$ has canonical singularities
and denote by $K_{\F}$ its canonical divisor. We say that $\F$ is
of \emph{adjoint general type} if
$aK_{\F}+bK_X$ is big for some positive integers $a$ and $b$.
This is equivalent to the definition of Pereira--Svaldi
\cite[Definition~3.4]{PS2019}, as we recall in \autoref{geo:section}.
In particular, a foliation of general type is of adjoint general type.

Spicer--Svaldi \cite[Theorem~1.4]{SS2023} proved that there exists
a positive number $\epsilon$, independent of $(X,\F)$, such that
$K_{\F}+tK_X$ is big for any $0<t<\epsilon$, provided that
$\F$ is of general type with canonical singularities. They asked
for an effective value of $\epsilon$ \cite[Problem~1]{SS2023}.
For adjoint foliated pairs with invariant boundary and $\eta$-lc
ambient pairs, Vassiliadis \cite[Theorem~5.11]{Vass2025} gave an
explicit bound.

For a foliation $\F$ of adjoint general type, we denote by
\begin{equation}\label{main:tau-definition}
 \tau(X,\F)=\sup\{t\ge0\mid K_{\F}+tK_X\text{ is pseudo-effective}\}
\end{equation}
the pseudo-effective threshold of $(X,\F)$. Our first result gives
the optimal value of $\epsilon$ in the above question.

\begin{maintheorem}\label{main:threshold}
Let $(X,\F)$ be a foliated surface of adjoint general type with
canonical singularities. Then the pseudo-effective threshold satisfies
\[
 \tau(X,\F)\ge\frac1{12}.
\]
In particular, $K_X+12K_{\F}$ is pseudo-effective and
$K_{\F}+tK_X$ is big for any $0<t<1/12$.
\end{maintheorem}

The lower bound in \autoref{main:threshold} is sharp. In fact, in
\autoref{sharp:section} we construct a foliation $\F$ of general type
on a rational surface $X$ with $\tau(X,\F)=1/12$. In this example
the linear system $|K_X+12K_{\F}|$ consists of a single member.

By the adjoint minimal model program of Spicer--Svaldi, the main
step in the proof of \autoref{main:threshold} is to show that
$|K_S+jK_{\Hh}|$ is nonempty for some $1\le j\le12$, where
$(S,\Hh)$ is the minimal resolution of a foliated del Pezzo surface
of Picard number one. For this we use the Camacho--Sad formula
and the Riemann--Roch theorem.

In their study of rational fibrations, Pereira--Svaldi
\cite[Theorem~6.7 and Problem~6.8]{PS2019} asked for uniform bounds
on the coefficients of an adjoint divisor with a nonzero section.
When $K_{\F}$ is big and $\Kod(X)\ne0$, Vassiliadis
\cite[Theorem~1.3]{Vass2025} obtained explicit bounds for the
coefficients $a$ and $b$ of $aK_{\F}+bK_X$. We prove the following
nonvanishing theorem.

\begin{maintheorem}\label{main:nonvanishing}
Let $(X,\F)$ be a foliated surface of adjoint general type with
canonical singularities. Then there exists an integer
$j\in\{1,\ldots,10,12\}$ such that
\[
 H^0(X,K_X+jK_{\F})\ne0.
\]
\end{maintheorem}

The upper bound $12$ is sharp even if we allow an arbitrary positive
integral coefficient of $K_X$. Indeed, for the above example,
$|aK_{\F}+bK_X|\ne\varnothing$ implies $a\ge12b$ whenever $b>0$.
In the notation of Pereira--Svaldi, we have
\[
 mK_{\F}+nN^*_{\F}=(m-n)K_{\F}+nK_X,
\]
where $N^*_{\F}$ is the conormal bundle of $\F$. Thus one can take
$n=1$ and $m\le13$ in \cite[Problem~6.8]{PS2019} for foliations of
adjoint general type. The same example shows that $m\ge13n$
whenever $n>0$ and the system is nonempty.

The difficulty in proving \autoref{main:nonvanishing} is that
$K_{\F}$ need not be big. On a common smooth model, the
Riemann--Roch formula gives lower bounds for
$h^0(X,K_X+jK_{\F})$. We take weighted sums of these inequalities
and use the Milnor numbers of the singularities along the invariant
chains. If all eleven systems in \autoref{main:nonvanishing} were
empty, the number of chains of type $[-2,-2]$ would lie strictly
between two consecutive integers.

As an application of \autoref{main:nonvanishing}, we obtain the
following criterion for rational fibrations in terms of $14$ linear
systems.

\begin{corollary}\label{main:rational-test}
Let $(X,\F)$ be a foliated surface with canonical singularities.
Then $\F$ is birationally a fibration by rational curves if and only if
\[
 \begin{aligned}
 H^0(X,jK_{\F})&=0 &&\text{for }j\in\{8,10,12\},\\
 H^0(X,K_X+jK_{\F})&=0 &&\text{for }j\in\{1,\ldots,10,12\}.
 \end{aligned}
\]
\end{corollary}

Finally, we consider the volume of $K_{\F}+tK_X$.
For foliations of general type, Spicer--Svaldi
\cite[Theorem~1.5]{SS2023} proved the existence of a uniform
positive lower bound for this volume when $t$ is sufficiently
small. The following theorem gives an explicit lower bound on the
whole interval in \autoref{main:threshold}.

\begin{theorem}\label{main:volume}
Let $(X,\F)$ be a foliated surface of adjoint general type with
canonical singularities. Then for any $0<t<1/12$, we have
\[
 \vol(K_{\F}+tK_X)\ge\frac1{60}\min\{t,1-12t\}^2.
\]
\end{theorem}

The constant $1/60$ in \autoref{main:volume} is optimal. In fact,
for the foliated surface in \autoref{ex:boundary}, we have
\[
 \vol(K_{\F}+tK_X)=\frac{(1-12t)^2}{60}
 \qquad\text{for }0\le t\le\frac1{12}.
\]
Thus equality holds in \autoref{main:volume} for every
$1/13\le t<1/12$.

In \cite{Manuscript}, we proved that $\vol(\F)\ge1/6$ for a
foliation of general type with positive geometric genus. The main
idea was to study the intersections of the nef part of $K_{\F}$
with the components of an effective canonical divisor. To prove
\autoref{main:volume}, it suffices to show that
\[
 \vol(K_X+13K_{\F})\ge\frac1{60}.
\]
Here $|K_{\F}|$ may be empty. On a suitable smooth model
$(S,\Hh)$, \autoref{main:nonvanishing} provides an effective
divisor $D\in|K_S+jK_{\Hh}|$ for some $j\le12$.
Let $P$ be the nef part of $K_S+13K_{\Hh}$. Then $P\cdot D\le P^2$.
By studying $P\cdot C$ for the components $C$ of $D$, we show that
if $P^2<1/60$, then $D$ is supported on the negative part of
$K_S+13K_{\Hh}$. Applying the Riemann--Roch formula to
$K_S+iK_{\Hh}$ for $1\le i\le13$, we obtain a contradiction.

\vspace{2mm}
The paper is organized as follows. In \autoref{geo:section}, we
recall some basic facts about foliated surfaces. In
\autoref{nv:section}, we establish the Riemann--Roch formula for
adjoint divisors. We prove \autoref{main:threshold} in
\autoref{ps:section}, and \autoref{main:nonvanishing} and
\autoref{main:rational-test} in \autoref{nv:nonvanishing}.
In \autoref{vol:section}, we give a lower bound for the volume
of an effective big adjoint divisor. \autoref{anchor:section}
is devoted to the proof of \autoref{main:volume}. Finally, in
\autoref{sharp:section}, we give the example mentioned above.

\medskip
\noindent\textbf{AI Declaration:}
The main ideas of this paper are due to the authors.
AI was used during this research. In particular, AI extended the
weighted elimination method for Riemann--Roch identities, helping
the authors sharpen the original nonvanishing bounds for the
coefficients of $K_X$ and $K_{\F}$ from $(20,239)$ to $(1,12)$
in \autoref{main:nonvanishing}.
AI tools were also used for most of the computations and for
polishing the manuscript. All mathematical statements have been
independently checked by the authors, who take full responsibility
for the content.

\section{Preliminaries}\label{geo:section}

We recall some basic facts about foliated surfaces and refer to
\cite{Brunella2015,McQ2008} for more details.

Unless otherwise stated, $X$ is a smooth projective surface and $\F$
is a foliation on $X$ with canonical singularities. The tangent
bundle $T_{\F}$ of $\F$ is a saturated invertible subsheaf of $T_X$.
Its dual is the canonical bundle $K_{\F}$. We use the same notation
for a line bundle and a corresponding divisor. Denoting by
$N^*_{\F}$ the conormal bundle of $\F$, we have
\[
 K_X=K_{\F}+N^*_{\F}.
\]

An irreducible curve $C\subset X$ is called \emph{$\F$-invariant}
if $\F$ is tangent to $C$ at a general point of $C$. If $C$ is
not invariant, we denote by $\tang(\F,C)$ the total tangency number
of $\F$ with $C$. By the tangency formula \cite{Brunella2015},
\[
 \tang(\F,C)=K_{\F}\cdot C+C^2\ge0.
\]

A singular point of $\F$ is \emph{reduced} if the linear part of a
local generator of $T_{\F}$ has eigenvalues $\lambda_1,\lambda_2$
with $\lambda_2\ne0$ and $\lambda_1/\lambda_2\notin\QQ_{>0}$. We say
that $\F$ is reduced if all its singular points are reduced. By
Seidenberg's theorem \cite{Brunella2015}, every foliated surface
admits a reduced model obtained by a finite sequence of blow-ups.

Let $g\colon X'\to Y$ be a birational morphism from a smooth surface to
a normal surface, let $\G$ be a foliation on $Y$ and let $\F'$ be the
induced foliation on $X'$. Using Mumford's numerical pullback
\cite{Mumford1961}, we write
\[
 K_{\F'}=g^*K_{\G}+\sum_E a_{\G}(E)E,\qquad
 K_{X'}=g^*K_Y+\sum_E a_Y(E)E,
\]
where the sums run over the $g$-exceptional prime divisors. Our
conventions for canonical, terminal and log canonical foliation
singularities are those of \cite{McQ2008} and
\cite[Section~2]{SS2023}.

Let $f\colon V\to W$ be a birational morphism of normal projective
surfaces, and let $D_W$ be a $\QQ$-Cartier Weil divisor on $W$.
Suppose that $D_V=f^*D_W+E$ is integral, where $E$ is effective and
$f$-exceptional. Then $f_*\OO_V(kD_V)=\OO_W(kD_W)$ for every integer
$k\ge0$. In particular,
\begin{equation}\label{geo:birational-transfer}
 H^0(V,\OO_V(kD_V))=H^0(W,\OO_W(kD_W)),\qquad
 \vol(D_V)=\vol(D_W).
\end{equation}
We apply this observation to a birational morphism
$\pi\colon\widetilde X\to X$ of smooth surfaces. If
$\widetilde\F$ is the induced foliation, then
\[
 K_{\widetilde\F}=\pi^*K_{\F}+\sum_E a_EE,\qquad
 N^*_{\widetilde\F}=\pi^*N^*_{\F}+\sum_E c_EE,
\]
where $a_E\ge0$ because $\F$ is canonical, and $c_E\ge0$ by
\cite[Proposition~3.6]{PS2019}. Thus any nonnegative linear
combination of these divisors differs from the corresponding
pullback by an effective exceptional divisor. It follows that the
spaces of sections of $mK_{\F}+nN^*_{\F}$, for nonnegative integers
$m,n$, are unchanged on passing to a reduced resolution. The same
observation gives birational invariance of volume, bigness and
pseudo-effectivity for nonnegative real combinations of $K_{\F}$
and $N^*_{\F}$. In particular, it applies to
$aK_{\F}+bK_X=(a+b)K_{\F}+bN^*_{\F}$ when $a,b\ge0$.

\begin{definition}\label{geo:f-chain}
Let $\F$ be a foliation on a smooth surface $X$. An
\emph{$\F$-chain} is a connected curve
\[
 T=C_1+\cdots+C_r,\qquad C_j^2=-e_j,\quad e_j\ge2,
\]
where the $C_j$ are smooth $\F$-invariant rational curves.
Consecutive components meet transversely once, and nonconsecutive
components are disjoint. The foliation is reduced near $T$, and
\[
 K_{\F}\cdot C_1=-1,\qquad K_{\F}\cdot C_j=0\quad(2\le j\le r).
\]
In particular, $T$ is a Hirzebruch--Jung string. We write
$[-e_1,\ldots,-e_r]$ for this ordered chain.
\end{definition}

An $\F$-chain has negative definite intersection matrix and contracts
to a cyclic quotient singularity. If $\F$ is reduced and of general
type, then on a relatively minimal model the negative part of
$K_{\F}$ is supported on disjoint maximal $\F$-chains by
\cite{McQ2008} and \cite[Chapter~8]{Brunella2015}.

\subsection{Rational fibrations}

A fibration is a surjective morphism from a smooth projective
surface to a smooth projective curve with connected fibers. We say
that $\F$ is a \emph{rational fibration} if, after a birational
modification of $X$, it is induced by a fibration whose general
fiber is rational. We recall the following theorem of Miyaoka
\cite{Miyaoka1987}. See also \cite{SB1992,BM2016,Brunella2015}.

\begin{theorem}[Miyaoka]\label{geo:miyaoka}
If $K_{\F}$ is not pseudo-effective, then $\F$ is a rational
fibration.
\end{theorem}

\begin{lemma}\label{ext:psef}
Let $a,b$ be real numbers with $b\ge0$ and $a+b>0$. If $aK_{\F}+bK_X$
is big, then $\F$ is not a rational fibration. In particular, $K_{\F}$
is pseudo-effective.
\end{lemma}

\begin{proof}
Suppose that $\F$ is a rational fibration. Write
\[
 aK_{\F}+bK_X=(a+b)K_{\F}+bN^*_{\F}.
\]
Since $a+b>0$ and $b\ge0$, bigness is preserved on passing to a
resolution of the rational first integral. We may therefore assume
that $\F$ is induced by a morphism $X\to B$ with general fiber
$F\simeq\PP^1$. Along $F$, the foliation is the relative tangent
bundle, so $K_{\F}\cdot F=-2$ and $N^*_{\F}\cdot F=0$. Consequently,
\[
 (aK_{\F}+bK_X)\cdot F=-2(a+b)<0.
\]
This is impossible, since a big divisor has positive intersection
with the nef fiber class $F$. Thus $\F$ is not a rational fibration,
and $K_{\F}$ is pseudo-effective by \autoref{geo:miyaoka}.
\end{proof}

In \cite[Definition~3.4]{PS2019}, adjoint general type is defined by
requiring $mK_{\F}+nN^*_{\F}$ to be big for some $m,n>0$. This agrees
with our definition. Indeed, if
$mK_{\F}+nN^*_{\F}=(m-n)K_{\F}+nK_X$ is big, then
\autoref{ext:psef} implies that $K_{\F}$ is pseudo-effective. Adding
a sufficiently large multiple of $K_{\F}$ preserves bigness and
makes its coefficient positive. Conversely,
$aK_{\F}+bK_X=(a+b)K_{\F}+bN^*_{\F}$ has positive coefficients in
$K_{\F}$ and $N^*_{\F}$ whenever $a,b>0$.

\begin{lemma}\label{criterion:classification}
If $\F$ is not a rational fibration, then at least one of the
following holds.
\begin{enumerate}
\item $h^0(X,jK_{\F})>0$ for some $j\in\{8,10,12\}$.
\item $\F$ is of adjoint general type.
\end{enumerate}
\end{lemma}

\begin{proof}
By \autoref{geo:miyaoka}, $K_{\F}$ is pseudo-effective. We may pass
to a reduced relatively minimal model and apply the classification
of McQuillan \cite{McQ2008} and Brunella \cite{Brunella2015}, since
the relevant spaces of sections and bigness are unchanged under
these birational modifications.

Suppose first that $\Kod(\F)=2$. Then $K_{\F}$ is big, and the
openness of the big cone implies that $K_{\F}+\epsilon K_X$ is big
for all sufficiently small $\epsilon>0$. Thus (ii) holds.
For $\Kod(\F)=-\infty$, assertion (ii) follows from
\cite[Proposition~6.6]{PS2019}.

Suppose $\Kod(\F)=0$. Then the numerical dimension is zero by
\cite[Theorem~2.20]{PS2019}. By \cite[Theorem~2.18 and (2.1)]{PS2019}
and \cite{Pereira2005}, the canonical class of the foliation on
the nef model becomes trivial on a quasi-\'etale cyclic cover of
degree $i\in\{1,2,3,4,5,6,8,10,12\}$. Taking the norm gives a
linearly trivial $i$-th multiple on the nef model. Pulling back and
adding the integral negative part of $iK_{\F}$ gives a section on
the smooth model. Each possible $i$ divides one of $8,10,12$.

Finally, let $\Kod(\F)=1$ and consider the Iitaka fibration.
If its general fiber has genus at least two, (ii) holds by
\cite[Proposition~6.4]{PS2019}. In the elliptic case,
\cite[Theorem~2.19]{PS2019} gives either a non-isotrivial elliptic
fibration or a turbulent foliation. In both cases $12K_{\F}$ has
a section by \cite[Proposition~4.2 and the proof of
Proposition~4.12]{CLP2018}.

In the remaining case $\F$ is Riccati. On its nef model, the
canonical bundle formula over the base curve $B$ gives a divisor
\[
 D_B=K_B+\sum_i(1-1/o_i)p_i+\sum_j b_jq_j,\qquad
 o_i\in\ZZ_{\ge2},\quad 2b_j\in\ZZ_{\ge2},
\]
of positive degree, with an injection
$H^0(B,\lfloor mD_B\rfloor)\hookrightarrow H^0(X,mK_{\F})$ for
$m\ge1$ \cite[Section~4.3, (2) and Lemma~4.9]{CLP2018}.
For $g(B)>0$ the assertion follows from effectivity of a canonical
divisor on $B$. For $B=\PP^1$ we show that
$\deg\lfloor12D_B\rfloor\ge0$. In computing this degree, replace
each $b_j$ by $2b_j$ copies of $1/2$. We now have coefficients
$1-1/o$ with sum greater than two. Four or more coefficients
contribute at least $4\cdot6=24$ after multiplication and rounding.
If there are three, the ordered triple of denominators dominates
one of $(2,3,7),(2,4,5),(3,3,4)$ coordinatewise. The respective
rounded sums for these triples are $24,24,25$. This proves (i).
\end{proof}

\subsection{The adjoint minimal model program}

We recall the adjoint minimal model program of Spicer--Svaldi
\cite[Theorem~3.1 and Lemmas~2.16, 2.19--2.20]{SS2023}.

\begin{theorem}[Spicer--Svaldi]\label{geo:structural-input}
Let $X$ be a smooth projective complex surface and let $\F$ be a
rank-one foliation on $X$ with canonical singularities. Fix a rational
number $0<\epsilon<1/5$. Then we can run a
$(K_{\F}+\epsilon K_X)$-MMP $\pi\colon X\to Y$ to a normal projective
surface. Each birational step $X_i\to X_{i+1}$ contracts a curve $E_i$
with $(K_{\F_i}+\epsilon K_{X_i})\cdot E_i<0$, where $\F_i$ is the
induced foliation on $X_i$. Put $\G=\pi_*\F$. Then the following hold.
\begin{enumerate}
\item $Y$ is klt, $\G$ is log canonical, and
 $a_{\G}(E)+\epsilon a_Y(E)\ge0$ for every divisorial valuation $E$
 exceptional over $Y$.
\item If $K_{\F}+\epsilon K_X$ is pseudo-effective, then
 $K_{\G}+\epsilon K_Y$ is nef. Otherwise there is a contraction
 $Y\to Z$ with $\dim Z<2$ and $\rho(Y/Z)=1$ such that
 $-(K_{\G}+\epsilon K_Y)$ is ample over $Z$.
\end{enumerate}
\end{theorem}

We apply the above theorem to describe the negative part of a
big adjoint divisor on a suitable smooth model.

\Needspace{16\baselineskip}
\begin{theorem}\label{geo:chain-model}
Let $X$ be a smooth projective complex surface and let $\F$ be a
rank-one foliation on $X$ with reduced singularities. Let $m,n$ be
positive integers with $m>5n$, and assume that
$D_X=mK_{\F}+nK_X$ is big. Then there is a birational morphism
$\rho\colon X\to S$ to a smooth projective surface such that the
induced foliation $\Hh=\rho_*\F$ is log canonical and the Zariski
decomposition
\[
 D_S=mK_{\Hh}+nK_S=P+N
\]
has $P$ nef and big and $N$ supported on disjoint $\Hh$-chains, and
\[
 D_X=\rho^*D_S+Z
\]
for an effective integral $\rho$-exceptional divisor $Z$. In particular,
\[
 h^0(X,D_X)=h^0(S,D_S),\qquad \vol(D_X)=\vol(D_S)=P^2.
\]
\end{theorem}

\begin{proof}
We first contract the $\F$-exceptional $(-1)$-curves, obtaining
$X\to X_0$. For each such contraction $f\colon V\to W$, with
exceptional curve $E$, we have
\[
 K_{\F_V}=f^*K_{\F_W}+aE,\qquad K_V=f^*K_W+E,
 \qquad a\in\{0,1\},
\]
by \cite[Chapter~5]{Brunella2015}. Hence
$D_V=f^*D_W+(ma+n)E$, where $ma+n>0$. It is therefore enough to
prove the theorem on $X_0$ and compose the resulting morphism with
$X\to X_0$. In particular, sections and volume are preserved by
\eqref{geo:birational-transfer}. We replace $X$ by $X_0$.

Let $\pi\colon X\to Y$ be the MMP of
\autoref{geo:structural-input} with $\epsilon=n/m$, and set
$\G=\pi_*\F$. Since $D_X$ is big, the divisor
$D_Y=mK_{\G}+nK_Y$ is nef and big. Write
\[
 D_X=\pi^*D_Y+N_X.
\]
At each step of the MMP, the contracted curve $E$ satisfies
$D\cdot E<0$. Its coefficient in the difference between $D$ and the
pullback of its image is $D\cdot E/E^2>0$. Since pullbacks of
effective divisors are effective, every $\pi$-exceptional prime
divisor occurs in $N_X$ with positive coefficient. Moreover,
$\pi^*D_Y$ is nef and orthogonal to each component of $N_X$, so this
is the Zariski decomposition of $D_X$. In particular,
\begin{equation}\label{geo:strict-positivity}
 a_{\G}(E)+\frac nm a_Y(E)=\frac1m\operatorname{mult}_E(N_X)>0
\end{equation}
for every $\pi$-exceptional prime divisor $E$. Moreover, by
\cite[Proposition~1.17 and its proof]{Chen2021}, $\pi$ is the minimal
resolution of the foliation $\G$ over each point of $Y$.

We claim that every singular point of $Y$ is a cyclic quotient
singularity and that the exceptional locus of its minimal resolution
is a foliation chain. Let $p\in Y$ be singular, and let
$h\colon W\to Y$ be the minimal
resolution near $p$, with induced foliation $\Hh_W$. Since $Y$ is
klt, the $h$-exceptional curves are smooth rational curves of
self-intersection at most $-2$. Adjunction and the negativity lemma
give $a_Y(E)\le0$ for each such curve. The morphism $\pi$ factors
through $h$, so \eqref{geo:strict-positivity} implies
\[
 a_{\G}(E)>0
\]
for every $h$-exceptional divisor $E$.

Suppose that $\G$ is not canonical at $p$. By
\cite[Lemmas~2.10--2.11]{SS2023}, $K_{\G}$ is Cartier at $p$ and
there is a log resolution of $(Y,p)$ on which all exceptional
foliation discrepancies are nonpositive. This resolution dominates
$h$, contradicting the strict positivity just proved. Hence $\G$ is
canonical at $p$, and we may apply McQuillan's classification
\cite[Theorem~III.3.2 and Section~III.3.bis]{McQ2008}.

The elliptic Gorenstein case is excluded because $Y$ is klt. If the
exceptional configuration is a chain on which $K_{\Hh_W}$ is
numerically trivial, then all foliation discrepancies vanish, which
is again impossible. Suppose instead that the configuration has a
bad tail. There are then two $(-2)$-curves $B_1,B_2$ with
$K_{\Hh_W}\cdot B_i=-1$, meeting a component $C_0$ with
$K_{\Hh_W}\cdot C_0=1$, and $K_{\Hh_W}$ is trivial on the remaining
components. In this case,
\[
 K_{\Hh_W}-h^*K_{\G}=\frac12(B_1+B_2),
\]
so $a_{\G}(C_0)=0$, a contradiction. The remaining possibility is
that $p$ is a cyclic quotient singularity, $\G$ is terminal at $p$,
and $h^{-1}(p)$ is an $\Hh_W$-chain. In particular, $h$ also resolves
the foliation. By the minimality of $\pi$ as a foliation resolution,
$\pi$ agrees with $h$ near $p$.

Let $\nu\colon S\to Y$ be the minimal resolution and let
$\Hh=\nu^{-1}_*\G$. We have proved that $\Exc(\nu)$ is a disjoint
union of $\Hh$-chains and that $\pi=\nu\circ\rho$, where
$\rho\colon X\to S$ is an isomorphism near
$\nu^{-1}(\Sing Y)$. Thus every $\rho$-exceptional prime divisor
$E$ lies over a smooth point of $Y$. Both $K_{\G}$ and $K_Y$ are
Cartier at that point, so $ma_{\G}(E)+na_Y(E)$ is a positive integer
by \eqref{geo:strict-positivity}. Consequently,
\[
 D_X=\rho^*D_S+Z,\qquad D_S=mK_{\Hh}+nK_S,
\]
where $Z$ is effective, integral and $\rho$-exceptional.

On $S$ we have $D_S=\nu^*D_Y+N$, where $N\ge0$ is supported on the
chains in $\Exc(\nu)$. Since $\nu^*D_Y$ is nef and big and is
orthogonal to these chains, this is the Zariski decomposition of
$D_S$. The foliation $\Hh$ is reduced near $\Exc(\nu)$ and agrees
with $\G$ away from it, hence is log canonical. Finally,
\eqref{geo:birational-transfer} gives the asserted equalities of
sections and volume.
\end{proof}

\subsection{Discrepancies along a chain}

Let $\F$ be a foliation on a smooth surface $X$, and let
$T=C_1+\dots+C_r$ be an $\F$-chain, ordered as in
\autoref{geo:f-chain}. Put $e_j=-C_j^2$ and
$M_T=(-C_i\cdot C_j)_{i,j}$. Following
\cite[Section~2]{Manuscript}, define
\[
 \begin{aligned}
  &\mu_0=0,\qquad \mu_1=1,\qquad
   \mu_{j+1}=e_j\mu_j-\mu_{j-1},\\
  &\xi_{r+1}=0,\qquad \xi_r=1,\qquad
   \xi_{j-1}=e_j\xi_j-\xi_{j+1}.
 \end{aligned}
\]
For $1\le j\le r$, these are the determinants of the subchains
$C_1+\dots+C_{j-1}$ and $C_{j+1}+\dots+C_r$, respectively, with the
empty determinant equal to $1$. In particular,
\[
 d:=\det M_T=\mu_{r+1}=\xi_0.
\]

Let $f\colon U\to V$ contract $T$ in a neighborhood $U$ of $T$,
and let $\mathcal L=f_*\F$ be the induced foliation. Write
\[
 K_{\F}|_U=f^*K_{\mathcal L}+\sum_j\alpha_jC_j,\qquad
 K_U=f^*K_V-\sum_j\beta_jC_j.
\]
Thus $\alpha_j=a_{\mathcal L}(C_j)$ and $\beta_j=-a_V(C_j)$. When
$T$ is a connected component of the support of the negative part of
$mK_{\F}+nK_X$, the coefficient of $C_j$ in that part is
$m\alpha_j-n\beta_j$. Set
\[
 q=1+\frac{\beta_r}{\alpha_r},\qquad
 J=\sum_jJ_jC_j,\qquad J_j=(q-1)\alpha_j-\beta_j.
\]

\begin{lemma}\label{nv:integral-correction}\label{geo:chain-parameters}
With the notation above, the following hold.
\begin{enumerate}
\item For $i\le j$ we have $(M_T^{-1})_{ij}=\mu_i\xi_j/d$. In particular,
 $M_T^{-1}$ has positive entries. Moreover,
 \begin{equation}\label{geo:discrepancy-coefficients}
  \alpha_j=\frac{\xi_j}{d},\qquad
  \beta_j=1-\frac{\xi_j+\mu_j}{d},
 \end{equation}
 so that $1>\alpha_1>\dots>\alpha_r=1/d$ and $0\le\beta_j<1$, and
 \begin{equation}\label{geo:chain-intersections}
  \Bigl(\sum_j\alpha_jC_j\Bigr)^2=-\alpha_1,\qquad
  K_X\cdot\sum_j\alpha_jC_j=1-\alpha_1-\frac1d.
 \end{equation}
\item The number $q=1+\sum_j(e_j-2)\mu_j$ is an integer with
 $1\le q<d$, and $J$ is an effective integral divisor with $J_r=0$.
\item Let $a,b>0$ and put $u=a-b(q-1)$. Then
 \[
  \sum_j(a\alpha_j-b\beta_j)C_j=u\sum_j\alpha_jC_j+bJ.
 \]
 All coefficients of this divisor are positive if and only if $u>0$,
 and in that case $q\le\lceil a/b\rceil$.
\end{enumerate}
\end{lemma}

\begin{proof}
The two recursions give
$\mu_{j+1}\xi_j-\mu_j\xi_{j+1}=d$ for every $j$. Multiplication
by $M_T$ now verifies the stated inverse. Since
$M_T(\alpha_j)_j=(1,0,\ldots,0)^t$, its first column gives
$\alpha_j=\xi_j/d$. To compute the surface
discrepancies, intersect $K_U=f^*K_V-\sum_i\beta_iC_i$ with $C_j$.
Adjunction gives $K_U\cdot C_j=e_j-2$, and hence
$\sum_i(M_T)_{ji}\beta_i=e_j-2$. It follows that
\[
 \beta_j=\sum_i(M_T^{-1})_{ji}(e_i-2)=1-\frac{\xi_j+\mu_j}{d},
\]
where the second equality follows from the recursions. These also
give $1>\alpha_1>\dots>\alpha_r=1/d$, and the displayed expression for
$\beta_j$ gives $0\le\beta_j<1$. Since
\[
 \Bigl(\sum_j\alpha_jC_j\Bigr)\cdot C_i=-\delta_{i1},
\]
the square of $\sum_j\alpha_jC_j$ is $-\alpha_1$. On the other hand,
adjunction and the recursion for $\xi_j$ give
\[
 K_X\cdot\sum_j\alpha_jC_j
 =\sum_j(e_j-2)\alpha_j
 =1-\alpha_1-\alpha_r.
\]
This proves (i).

At the last component, \eqref{geo:discrepancy-coefficients} gives
$q=d-\mu_r$. Subtracting consecutive terms in the recursion for
$\mu_j$, we obtain
\[
 q=d-\mu_r=1+\sum_j(e_j-2)\mu_j.
\]
Thus $q$ is an integer with $1\le q<d$. By definition, $J_r=0$, and
the discrepancy equations give
\[
 \sum_i(M_T)_{ji}J_i=(q-1)\delta_{j1}-(e_j-2)\qquad(1\le j\le r).
\]
Starting with $J_r=0$, the last $r-1$ equations determine
$J_{r-1},\dots,J_1$ successively as integers, since the nonzero
off-diagonal entries of $M_T$ are $-1$. To see that $J$ is effective,
note that $\mu_j$ increases and $\xi_j$ decreases with $j$. The
inverse-matrix formula therefore gives
$(M_T^{-1})_{jk}\le\mu_k\alpha_j$ for all $j,k$, and hence
\[
 \beta_j=\sum_k(M_T^{-1})_{jk}(e_k-2)
 \le\alpha_j\sum_k(e_k-2)\mu_k=(q-1)\alpha_j.
\]
Thus $J_j\ge0$, proving (ii).

Finally, the identity in (iii) follows directly from the definition
of $J$. Since $J_r=0$ and $\alpha_r=1/d$, positivity of all
coefficients implies $u/d>0$. Conversely, if $u>0$, then each
coefficient $u\alpha_j+bJ_j$ is positive by (i) and (ii). The
inequality $u>0$ is equivalent to $a/b>q-1$, and therefore implies
$q\le\lceil a/b\rceil$.
\end{proof}

For several chains, we indicate the chain in the notation, writing
$C_{T,j}$, $\alpha_{T,j}$, $\beta_{T,j}$, $\mu_{T,j}$, $\xi_{T,j}$,
$d_T$, $q_T$ and $J_T$.

\subsection{A common model on an interval}

In the proofs of \autoref{main:nonvanishing} and
\autoref{main:volume}, we need to compare the Zariski decompositions
of $tK_{\F}+K_X$ for different values of $t$. The following
proposition allows us to work on the same smooth model.

\begin{proposition}\label{geo:integer-walls}
Assume that $\F$ is reduced. Let $I\subset(5,\infty)$ be an open
interval containing no integer such that $D(t)=tK_{\F}+K_X$ is big for
every $t\in I$, and let $D(t)=P(t)+N(t)$ be its Zariski decomposition.
Then $\Supp N(t)$ is independent of $t\in I$. Moreover, the morphism
$\rho\colon X\to S$ in \autoref{geo:chain-model} can be chosen
independently of the rational parameter $t=m/n\in I$.
\end{proposition}

\begin{proof}
Suppose that $\Supp N(t)$ changes at $t_0\in I$. Zariski chambers
are locally finite in the big cone, and the positive and negative
parts vary continuously there
\cite[Theorem~1.1 and Proposition~1.14]{BKS2004}. We may therefore
choose a one-sided interval $I_0\subset I$ with endpoint $t_0$ such
that $\Supp N(t)=\Sigma$ is constant on $I_0$ and the coefficient
of some component of $\Sigma$ tends to zero as $t\to t_0$.

For rational $t\in I_0$, \autoref{geo:chain-model} and its proof
give a morphism $X\to Y$ contracting exactly $\Sigma$. Since the
contraction of a fixed exceptional locus is unique, $Y$ and its
minimal resolution $S$ are independent of $t\in I_0\cap\QQ$.
The same is true of the induced morphism $\rho\colon X\to S$.
Writing $\Hh=\rho_*\F$, we have
\[
 N(t)=\rho^*N_S(t)+\sum_E(ta_E+b_E)E,\qquad ta_E+b_E>0,
\]
where $N_S(t)$ is the negative part of $tK_{\Hh}+K_S$. Here $E$
runs over the $\rho$-exceptional prime divisors, and $a_E,b_E$ are
their foliation and surface discrepancies over $(S,\Hh)$. By
continuity, it suffices to compute the limits of the coefficients
along rational values of $t$.

Let $T$ be a chain in the support of $N_S(t)$. By
\autoref{geo:chain-parameters}, the coefficient of $C_{T,j}$ is
\[
 (t-q_T+1)\alpha_{T,j}+J_{T,j},
\]
where $\alpha_{T,j}>0$ and $J_{T,j}\ge0$. Positivity of the chain
coefficients is equivalent to $t>q_T-1$. Passing to the limit gives
$t_0\ge q_T-1$. Since $q_T$ is an integer and $t_0\notin\ZZ$, this
inequality is strict. Thus every chain coefficient has a positive
limit.

Now let $E$ be $\rho$-exceptional. Since $S$ is smooth and $\Hh$ is
log canonical, we have $a_E\in\ZZ_{\ge-1}$ and
$b_E\in\ZZ_{>0}$. If $a_E\ge0$, then $ta_E+b_E\ge1$. If
$a_E=-1$, positivity for $t\in I_0\cap\QQ$ gives $b_E\ge t_0$.
Again, integrality implies $b_E>t_0$, so $ta_E+b_E$ has a positive
limit in this case as well.

Every component of $\Sigma$ is either the strict transform of a
chain component or is $\rho$-exceptional. The preceding two
computations, together with $\rho^*N_S(t)\ge0$, show that every such
component has a positive limiting coefficient in $N(t)$. This
contradicts the choice of $I_0$.
Hence $\Supp N(t)$ is constant on $I$. Uniqueness of the contraction
then gives a common $Y$, and therefore a common morphism
$\rho\colon X\to S$, for all rational $t\in I$.
\end{proof}

\section{Riemann--Roch for adjoint divisors}\label{nv:section}

Let $(S,\F)$ be a foliated surface and let $D$ be a big integral
divisor on $S$. Write $D=P+N$ for its Zariski decomposition.
In this section we compute $h^0(S,K_S+D)$ when the support of $N$
is a disjoint union of $\F$-chains. For the correction terms at
cyclic quotient singularities, we refer to
\cite[Section~1.1.3]{HL2021}. A related computation for an $A_r$
chain can be found in \cite[Example~4.4]{JL2025}.

For an $\F$-chain $T=C_1+\dots+C_r$ we put
\[
 A_T=\sum_{j=1}^r\alpha_{T,j}C_{T,j},
\]
where the $\alpha_{T,j}$ are the foliation discrepancies of
\autoref{geo:chain-parameters}. Thus $A_T\cdot C_{T,j}=-\delta_{j1}$
and $0<\alpha_{T,j}<1$.

\begin{lemma}[Adjoint Riemann--Roch]\label{nv:unified-RR}
Let $S$, $\F$ and $D=P+N$ be as above. Suppose that for every chain
$T$ in $\Supp N$ we have
\[
 N_T=u_TA_T+I_T,
\]
where $N_T$ is the part of $N$ supported on $T$, $u_T$ is a positive
integer, and $I_T$ is an integral divisor supported on $T$. Put
$L=D-\sum_TI_T$. Then the following hold.
\begin{enumerate}
\item $\lfloor N\rfloor$ is contained in the fixed part of $|K_S+D|$,
 so that
 \begin{equation}\label{nv:fixed-part-identification}
  H^0(S,K_S+\lceil P\rceil)=H^0(S,K_S+D).
 \end{equation}
 If moreover every $I_T$ is effective, then also
 $H^0(S,K_S+L)=H^0(S,K_S+D)$.
\item We have
 \begin{equation}\label{nv:RR-integral}
  h^0(S,K_S+D)=\chi(\OO_S)+\frac12L\cdot(L+K_S)
        +\sum_T\sum_{\ell=1}^{u_T}\lfloor\ell\alpha_{T,1}\rfloor.
 \end{equation}
\end{enumerate}
\end{lemma}

\begin{proof}
We first prove (i). Let $E\in|K_S+D|$, let $T$ be a chain in $\Supp N$,
and let $f\colon U\to V$ be the contraction of $T$ in a neighborhood
$U$ of $T$. Recall that $K_U=f^*K_V-\sum_i\beta_iC_i$ with
$0\le\beta_i<1$. Since $P\cdot C_i=0$ for every $i$, the divisor
\[
 E|_U-N|_U+\sum_i\beta_iC_i\sim_{\QQ}(P+f^*K_V)|_U
\]
is numerically trivial on every $C_i$, so it equals $f^*f_*(E|_U)$,
which is effective. Hence the coefficient of $C_i$ in $E$ is at least
$\operatorname{mult}_{C_i}N-\beta_i>\operatorname{mult}_{C_i}N-1$, and
since $E$ is integral, it is at least
$\lfloor\operatorname{mult}_{C_i}N\rfloor$. Thus $E\ge\lfloor N\rfloor$,
which proves \eqref{nv:fixed-part-identification}, since
$\lceil P\rceil=D-\lfloor N\rfloor$. If every $I_T$ is effective, then
$\sum_TI_T\le\lfloor N\rfloor$, and the second assertion follows.

We now prove (ii). The fractional part $\lceil P\rceil-P=\{N\}$ is
supported on the chains, so it has simple normal crossing support.
Since $P$ is nef and big, Kawamata--Viehweg vanishing
\cite[Section~9.1.C]{LazII2004} gives
$H^i(S,K_S+\lceil P\rceil)=0$ for $i>0$, and therefore
\begin{equation}\label{nv:vanishing-RR}
 h^0(S,K_S+D)=\chi\bigl(S,K_S+\lceil P\rceil\bigr).
\end{equation}

Fix a chain $T$ and omit the subscript $T$ from its components and
coefficients. For $k\ge0$ put
\[
 F_k=\lfloor kA_T\rfloor,\qquad R_k=kA_T-F_k,\qquad
 Z_k=F_k-F_{k-1}\quad(k\ge1).
\]
Since $0<\alpha_i<1$, the divisor $Z_k$ is reduced, and the coefficient
of $C_1$ in $Z_k$ is $\lfloor k\alpha_1\rfloor-\lfloor(k-1)\alpha_1\rfloor$.
Each connected component $\Gamma$ of $Z_k$ is a subchain of $T$. We have $A_T\cdot\Gamma=-1$ if $C_1\subset\Gamma$, and zero
otherwise. We claim that
\begin{equation}\label{nv:component-degree}
 F_k\cdot\Gamma=-1+(k-1)A_T\cdot\Gamma.
\end{equation}
Since $R_k\cdot\Gamma=kA_T\cdot\Gamma-F_k\cdot\Gamma$ is an integer,
it suffices to show that
\[
 A_T\cdot\Gamma<R_k\cdot\Gamma<2+A_T\cdot\Gamma.
\]
The coefficients of $R_k$ lie in $[0,1)$. Moreover,
$R_k=R_{k-1}+A_T-Z_k$, so $R_k-A_T$ has negative coefficients on
$\Gamma$. Every component outside $\Gamma$ meeting it lies outside
$Z_k$, where these coefficients are nonnegative. For $C_i\subset\Gamma$,
we have $C_i\cdot\Gamma\le C_i^2+2\le0$, strictly at the ends of
$\Gamma$. Thus $(R_k-A_T)\cdot\Gamma>0$. On the other hand, the
components of $R_k$ along $\Gamma$ contribute a nonpositive amount to
$R_k\cdot\Gamma$. At most $2+A_T\cdot\Gamma$ components outside
$\Gamma$ meet it, each once and with coefficient less than one in
$R_k$. This proves the upper bound and hence
\eqref{nv:component-degree}.

The connected components $\Gamma$ of $Z_k$ are disjoint chains of
smooth rational curves, so $\Gamma\cdot(\Gamma+K_S)=-2$. Using
$F_k=F_{k-1}+Z_k$ and \eqref{nv:component-degree}, we obtain
\[
\begin{aligned}
 &\frac12F_k\cdot(F_k-K_S)
       -\frac12F_{k-1}\cdot(F_{k-1}-K_S)\\
 &\qquad=F_k\cdot Z_k-\frac12Z_k\cdot(Z_k+K_S)
       =\sum_{\Gamma}(F_k\cdot\Gamma+1)\\
 &\qquad=-(k-1)\bigl(\lfloor k\alpha_1\rfloor
                         -\lfloor(k-1)\alpha_1\rfloor\bigr).
\end{aligned}
\]
Summing over $1\le k\le u_T$ and using $F_0=0$, we obtain
\begin{equation}\label{nv:rounding-sum}
 \frac12F_{u_T}\cdot(F_{u_T}-K_S)+u_T\lfloor u_T\alpha_1\rfloor
 =\sum_{k=1}^{u_T}\lfloor k\alpha_1\rfloor.
\end{equation}

We return to the whole surface, and put $F_T=\lfloor u_TA_T\rfloor$. Since
$I_T$ is integral, $\lfloor N\rfloor=\sum_T(F_T+I_T)$, and hence
$\lceil P\rceil=L-\sum_TF_T$. Moreover
$L=P+\sum_Tu_TA_T$, so that $L\cdot C_{T,j}=-u_T\delta_{j1}$ and
$L\cdot F_T=-u_T\lfloor u_T\alpha_{T,1}\rfloor$. The divisors $F_T$ have
disjoint supports, so Riemann--Roch gives
\[
\begin{aligned}
 \chi\bigl(S,K_S+\lceil P\rceil\bigr)
 ={}&\chi(\OO_S)+\frac12L\cdot(L+K_S)\\
 &+\sum_T\left(\frac12F_T\cdot(F_T-K_S)
                +u_T\lfloor u_T\alpha_{T,1}\rfloor\right).
\end{aligned}
\]
Together with \eqref{nv:vanishing-RR} and \eqref{nv:rounding-sum},
this proves \eqref{nv:RR-integral}.
\end{proof}

We apply \autoref{nv:unified-RR} first to multiples of $K_{\F}$
and then to adjoint divisors.

\begin{corollary}\label{nv:canonical-RR}\label{nv:shifted-RR}
\begin{enumerate}
\item Suppose that $K_{\F}=P+N$ is the Zariski decomposition, with
 $P$ nef and big and $N=\sum_TA_T$ for disjoint $\F$-chains
 $T$. Then for every integer $j\ge1$,
 \[
  h^0(S,K_S+jK_{\F})
  =\chi(\OO_S)+\frac12\bigl(j^2K_{\F}^2+jK_{\F}\cdot K_S\bigr)
    +\sum_T\sum_{\ell=1}^j\lfloor\ell\alpha_{T,1}\rfloor.
 \]
\item Let $\F$ be a reduced foliation on a smooth projective surface
 $X$. Let $a,b$ be positive integers with $a>5b$ such that
 $D_X=aK_{\F}+bK_X$ is big, and let
 $\rho\colon X\to S$, $D=aK_{\Hh}+bK_S=P+N$ be as in
 \autoref{geo:chain-model}. For every chain $T$ in $\Supp N$ put
 $u_T=a-b(q_T-1)$, and let $L=D-b\sum_TJ_T$. Then every $u_T$ is a
 positive integer,
 \begin{equation}\label{nv:mixed-RR}
  h^0\bigl(X,aK_{\F}+(b+1)K_X\bigr)
  =\chi(\OO_X)+\frac12L\cdot(L+K_S)
   +\sum_T\sum_{\ell=1}^{u_T}\lfloor\ell\alpha_{T,1}\rfloor,
 \end{equation}
 and there are natural identifications
 \begin{equation}\label{nv:section-identifications}
  H^0(X,K_X+D_X)=H^0(S,K_S+D)=H^0(S,K_S+\lceil P\rceil).
 \end{equation}
\end{enumerate}
\end{corollary}

\begin{proof}
(i) Apply \autoref{nv:unified-RR} to $D=jK_{\F}$, with $u_T=j$ and
$I_T=0$, so that $L=jK_{\F}$.

(ii) By \autoref{geo:chain-parameters}, the part of $N$ on a chain $T$
is $u_TA_T+bJ_T$, where $J_T$ is effective and integral, and $u_T>0$
because all coefficients of $N$ are positive. Since $K_X=\rho^*K_S+E_\rho$
with $E_\rho\ge0$ exceptional, $K_X+D_X$ differs from
$\rho^*(K_S+D)$ by an effective exceptional divisor, and
\eqref{geo:birational-transfer} gives the first identification in
\eqref{nv:section-identifications}. \autoref{nv:unified-RR}, applied
with $I_T=bJ_T$, gives the second one and \eqref{nv:mixed-RR}, since
$\chi(\OO_S)=\chi(\OO_X)$.
\end{proof}

\section{The pseudo-effective threshold}\label{ps:section}

In this section we prove \autoref{main:threshold}. We first study
the nonvanishing of adjoint divisors on a foliated del Pezzo surface
of Picard number one.

\subsection{Foliated del Pezzo surfaces of Picard number one}

Let $Y$ be a normal projective complex surface and let $\G$ be a
rank-one foliation on $Y$. We make the following assumptions.
\begin{enumerate}
\item $Y$ is klt, $\rho(Y)=1$ and $-K_Y$ is ample.
\item $\G$ is log canonical and $K_{\G}$ is ample.
\item There exists a real number $\epsilon>0$ such that
 \[
  a_{\G}(E)+\epsilon a_Y(E)\ge0
 \]
 for every prime divisor $E$ exceptional over $Y$.
\end{enumerate}
We refer to these assumptions as $(\ast)$.

Let $\nu\colon S\to Y$ be the minimal resolution, let $\Hh$ be the
induced foliation, and let $r$ be the number of $\nu$-exceptional
curves. For $p\in\Sing(\Hh)$, write $\mu_p(\Hh)$ for the Milnor
number at $p$, and let $\mu(\Hh)$ be the sum of these numbers.

\begin{lemma}\label{ps:smooth-model}
Assume $(\ast)$. The Zariski decomposition of $K_{\Hh}$ is
\[
 K_{\Hh}=P+N,\qquad P=\nu^*K_{\G},\qquad N=\sum_TA_T,
\]
where $P$ is nef and big and $T$ runs over disjoint $\Hh$-chains in
$\Exc(\nu)$. Moreover,
\[
 \chi(\OO_S)=1,\qquad c_2(S)=r+3,\qquad \mu(\Hh)\ge r.
\]
\end{lemma}

\begin{proof}
We first determine the discrepancies of $\G$ on $S$. Since $\nu$ is
the minimal resolution of a klt surface, every exceptional curve $E$
is smooth and rational, with $E^2\le-2$. Thus
$K_S\cdot E=-2-E^2\ge0$, and the negativity lemma gives
$a_Y(E)\le0$ for every $\nu$-exceptional curve $E$.

Let $p\in\Sing(Y)$ and suppose first that $\G$ is canonical at $p$.
By the classification of canonical foliation singularities
\cite[Theorem~III.3.2 and Section~III.3.bis]{McQ2008}, every component
of $\nu^{-1}(p)$ is $\Hh$-invariant. Since $Y$ is klt, the
discrepancy divisor over $p$ is either zero, a chain divisor $A_T$, or
$\frac12(B_1+B_2)$, where $B_1$ and $B_2$ are disjoint invariant
$(-2)$-curves with $K_{\Hh}\cdot B_i=-1$. In the last case each $B_i$
is itself an $\Hh$-chain and $A_{B_i}=\frac12B_i$, by
\autoref{geo:chain-parameters}. Hence the discrepancy divisor over
$p$ is a sum of divisors $A_T$ supported on disjoint $\Hh$-chains,
where the sum is allowed to be empty.

Now suppose that $\G$ is not canonical at $p$. By
\cite[Lemmas~2.10--2.11 and the proof of Lemma~4.4]{SS2023}, every
component $E$ of $\nu^{-1}(p)$ satisfies
$a_{\G}(E)=-\iota(E)$, where $\iota(E)=0$ if $E$ is invariant and
$\iota(E)=1$ otherwise. Our discrepancy assumption therefore gives
\[
 0\le a_{\G}(E)+\epsilon a_Y(E)\le-\iota(E)\le0.
\]
It follows that $E$ is invariant and $a_{\G}(E)=0$. Thus the fiber
over $p$ contributes nothing to the discrepancy divisor.

We have shown that every $\nu$-exceptional curve is invariant and
that
\[
 K_{\Hh}=\nu^*K_{\G}+\sum_TA_T.
\]
The divisor $\nu^*K_{\G}$ is nef and big and is orthogonal to every
exceptional curve. Since $\sum_TA_T$ is effective with negative
definite support, this is the Zariski decomposition of $K_{\Hh}$.

Since $Y$ is klt and $-K_Y$ is ample, Kawamata--Viehweg vanishing
gives $H^i(Y,\OO_Y)=0$ for $i>0$. Moreover, klt singularities are
rational, so $H^i(S,\OO_S)=H^i(Y,\OO_Y)$ by
\cite[Section~2.5 and Theorem~5.22]{KM1998}. Thus
$q(S)=p_g(S)=0$ and $\chi(\OO_S)=1$. By the Lefschetz $(1,1)$
theorem, $b_2(S)=\rho(S)=1+r$, and hence
\[
 c_2(S)=2+b_2(S)=r+3.
\]

It remains to prove that $\mu(\Hh)\ge r$. Fix a reduced exceptional fiber
$F=E_1+\cdots+E_s$. By \cite[Section~4.1]{KM1998}, its components
are smooth rational curves meeting transversally and its dual graph
is a tree. We claim that
\[
 \sum_{p\in\Sing(\Hh)\cap F}\mu_p(\Hh)\ge s.
\]
Suppose otherwise. Since all the $E_i$ are invariant, each of the
$s-1$ crossings is a singular point of $\Hh$. Therefore these are
the only singularities of $\Hh$ on $F$, and each has Milnor number
one. In particular, each crossing is a non-degenerate singularity.
If $E_i$ meets $E_j$, let $\lambda_{ij}$ denote the Camacho--Sad
index along $E_i$ at their intersection. Then
\[
 \lambda_{ij}\lambda_{ji}=1.
\]
Since the dual graph is a tree, we may choose nonzero complex
numbers $v_1,\ldots,v_s$ such that $v_1=1$ and
$v_j=-\lambda_{ij}v_i$ whenever $E_i$ meets $E_j$.
The Camacho--Sad formula \cite[Theorem~3.2]{Brunella2015} gives
\[
 E_i^2=\sum_{j:\,E_i\cdot E_j=1}\lambda_{ij},
\]
and consequently
\[
 E_i^2v_i+\sum_{j:\,E_i\cdot E_j=1}v_j
 =\left(E_i^2-\sum_{j:\,E_i\cdot E_j=1}\lambda_{ij}\right)v_i=0.
\]
Thus the nonzero vector $(v_1,\ldots,v_s)^t$ lies in the kernel of
the intersection matrix $(E_i\cdot E_j)_{i,j}$, contradicting its
negative definiteness. This proves the claim. Summing over the
exceptional fibers gives $\mu(\Hh)\ge r$, as required.
\end{proof}

\subsection{Nonvanishing on del Pezzo surfaces}

The following elementary lemma will also be used in the proof of
\autoref{main:volume}.

\begin{lemma}\label{ps:floor}
Let $x_1,\ldots,x_n\in(0,1)$ and let $A\ge-2$ be an integer.
Suppose
\[
 \sum_{i=1}^n\lfloor jx_i\rfloor=1-(j-1)A
 \qquad(2\le j\le10).
\]
Then $A=-2$, and three distinct entries are at least
$3/5,2/3,3/4$, respectively. In particular, the equalities cannot
hold for all $2\le j\le12$.
\end{lemma}

\begin{proof}
For $0<x<1$, we have
\[
 \lfloor6x\rfloor-\lfloor3x\rfloor-2\lfloor2x\rfloor\ge0,
\]
with equality precisely when $x\in(0,1/6)\cup[1/2,5/6)$, as one
checks on the intervals $[k/6,(k+1)/6)$. Applying the assumed
equalities for $j=2,3,6$, we obtain
\[
 0\le\sum_i\bigl(\lfloor6x_i\rfloor-\lfloor3x_i\rfloor
                         -2\lfloor2x_i\rfloor\bigr)=-A-2.
\]
Since $A\ge-2$, it follows that $A=-2$ and equality holds term by
term. Thus every $x_i$ belongs to $(0,1/6)\cup[1/2,5/6)$, and
\[
 \sum_i\lfloor jx_i\rfloor=2j-1
 \qquad(2\le j\le10).
\]
The equality for $j=2$ shows that exactly three of the $x_i$ lie in
$[1/2,5/6)$. Denote them by $b_1\le b_2\le b_3$. All the other
$x_i$ are smaller than $1/6$.

For $j=3,4$, only the $b_i$ contribute to the sum. The equality for
$j=3$ forces exactly two of them to be at least $2/3$, and the
equality for $j=4$ forces exactly one to be at least $3/4$. Hence
\[
 \frac12\le b_1<\frac23,\qquad
 \frac23\le b_2<\frac34,\qquad
 \frac34\le b_3<\frac56.
\]
It follows that
\[
 15=\sum_i\lfloor8x_i\rfloor
 \ge\lfloor8b_1\rfloor+\lfloor8b_2\rfloor+\lfloor8b_3\rfloor
 \ge4+5+6=15.
\]
All these inequalities are therefore equalities. In particular,
$b_1<5/8$ and every remaining $x_i$ is smaller than $1/8$, so these
remaining terms do not contribute for $j=5,7$ either.

We claim that $b_1\ge3/5$. Suppose instead that $b_1<3/5$.
Since $\lfloor5b_1\rfloor=2$ and
$\lfloor5b_2\rfloor=3$, the equality for $j=5$ now gives
$\lfloor5b_3\rfloor=4$, and hence $b_3\ge4/5$.

Similarly, if $b_1\ge4/7$, then
\[
 17=\sum_i\lfloor9x_i\rfloor\ge5+6+7=18,
\]
again a contradiction. Thus $b_1<4/7$, so
$\lfloor7b_1\rfloor=3$ and $\lfloor7b_3\rfloor=5$. The equality
for $j=7$ gives $\lfloor7b_2\rfloor=5$, or $b_2\ge5/7$. But then
\[
 19=\sum_i\lfloor10x_i\rfloor\ge5+7+8=20,
\]
a contradiction. Thus $b_1\ge3/5$ as claimed. In particular,
\[
 \sum_i\lfloor12x_i\rfloor\ge7+8+9=24>23=1-11A,
\]
proving the last assertion.
\end{proof}

The last assertion of \autoref{ps:floor} is sharp. Indeed, for
$(x_1,x_2,x_3)=(3/5,2/3,3/4)$ and $A=-2$, all the equalities hold
for $2\le j\le11$, whereas $\sum_i\lfloor12x_i\rfloor=24$.
These are also the coefficients $\alpha_{T,1}$ appearing in the
example of \autoref{sharp:section}.

We now apply the lemma to the Riemann--Roch formula on the minimal
resolution of $Y$.

\begin{proposition}\label{ps:endpoint}
Assume $(\ast)$. Then $h^0(Y,K_Y+jK_{\G})>0$ for some integer
$1\le j\le12$.
\end{proposition}

\begin{proof}
Let $\nu\colon S\to Y$ and $K_{\Hh}=P+N$ be as in
\autoref{ps:smooth-model}. An effective divisor linearly equivalent
to $K_S+jK_{\Hh}$ pushes forward to an effective divisor linearly
equivalent to $K_Y+jK_{\G}$. Thus it is enough to prove nonvanishing
on $S$.

Suppose, for a contradiction, that $h^0(S,K_S+jK_{\Hh})=0$ for
every $1\le j\le12$, and put $A=K_{\Hh}^2$. By
\autoref{nv:canonical-RR}(i) and $\chi(\OO_S)=1$, we have
\[
 0=1+\frac12\bigl(j^2A+jK_{\Hh}\cdot K_S\bigr)
 +\sum_T\sum_{\ell=1}^j\lfloor\ell\alpha_{T,1}\rfloor.
\]
Since $0<\alpha_{T,1}<1$, taking $j=1$ gives
$K_{\Hh}\cdot K_S=-A-2$. Subtracting consecutive equalities now
gives
\[
 \sum_T\lfloor j\alpha_{T,1}\rfloor
 =1-(j-1)A\qquad(2\le j\le12).
\]

It remains to bound $A$ from below. By
\cite[Proposition~1, p.~575]{Brunella1997} and
\autoref{ps:smooth-model},
\[
 r\le\mu(\Hh)
 =c_2(S)+K_{\Hh}^2-K_{\Hh}\cdot K_S=r+5+2A.
\]
Hence $A\ge-5/2$. Since $K_{\Hh}$ is a divisor on the smooth
surface $S$, $A$ is an integer, so $A\ge-2$. The preceding
equalities therefore contradict \autoref{ps:floor}, applied to the
numbers $\alpha_{T,1}$.
\end{proof}

\subsection{Proof of \autoref{main:threshold}}

We return to a foliation $\F$ with canonical singularities on a
smooth projective surface $X$.

\begin{proposition}\label{ext:chambers}
Suppose that $\F$ is of adjoint general type.
Then $12K_{\F}+K_X$ is pseudo-effective, and $tK_{\F}+K_X$ is big for
every real number $t>12$.
\end{proposition}

\begin{proof}
Choose $a_0,b_0\in\QQ_{>0}$ such that $a_0K_{\F}+b_0K_X$ is big.
By \autoref{ext:psef}, $K_{\F}$ is pseudo-effective.

Suppose that $12K_{\F}+K_X$ is not pseudo-effective. By
\autoref{geo:structural-input}, we may run a
$(K_{\F}+\frac1{12}K_X)$-MMP $\pi\colon X\to Y$ ending with a
Mori fiber space $f\colon Y\to Z$. Set $\G=\pi_*\F$. Then
$\dim Z\le1$, $\rho(Y/Z)=1$ and $-(12K_{\G}+K_Y)$ is $f$-ample.
Moreover, $K_{\G}$ is pseudo-effective and $a_0K_{\G}+b_0K_Y$ is
big, since these properties are preserved under birational
pushforward.

Suppose first that $\dim Z=1$, and let $F$ be a general fiber of
$f$. Then $F$ is a smooth curve contained in the smooth locus of
$Y$, and $F$ is nef with $F^2=0$. Since $K_{\G}\cdot F\ge0$ and
$(12K_{\G}+K_Y)\cdot F<0$, we have $K_Y\cdot F<0$. Adjunction
therefore gives $F\simeq\PP^1$ and $K_Y\cdot F=-2$.

Put $d=K_{\G}\cdot F$. The divisor $K_{\G}$ is Cartier near $F$,
so $d$ is a nonnegative integer. If $d=0$, then
\[
 (a_0K_{\G}+b_0K_Y)\cdot F=-2b_0<0,
\]
which is impossible since $a_0K_{\G}+b_0K_Y$ is big and $F$ is
nef. Thus $d\ge1$, and
\[
 (12K_{\G}+K_Y)\cdot F=12d-2\ge10>0,
\]
contrary to the choice of $f$.

Suppose now that $Z$ is a point. Since $\rho(Y)=1$ and $K_{\G}$
is pseudo-effective, either $K_{\G}\equiv0$ or $K_{\G}$ is ample.
In the first case, the ampleness of $-(12K_{\G}+K_Y)$ implies that
$K_Y$ is antiample, so $a_0K_{\G}+b_0K_Y\equiv b_0K_Y$ cannot be
big. Hence $K_{\G}$ is ample, and the ampleness of
$-(12K_{\G}+K_Y)$ then also implies that $-K_Y$ is ample. The
remaining conditions in $(\ast)$ follow from
\autoref{geo:structural-input}, with $\epsilon=1/12$.

By \autoref{ps:endpoint}, there is an integer $1\le j\le12$ such
that $K_Y+jK_{\G}$ is linearly equivalent to an effective divisor.
On the other hand,
\[
 K_Y+jK_{\G}=(K_Y+12K_{\G})-(12-j)K_{\G}
\]
is antiample, a contradiction. We conclude that $12K_{\F}+K_X$ is
pseudo-effective.

It remains to prove bigness for $t>12$. Put $t_0=a_0/b_0$, so that
$t_0K_{\F}+K_X$ is big. If $t\ge t_0$, then
\[
 tK_{\F}+K_X=(t_0K_{\F}+K_X)+(t-t_0)K_{\F}
\]
is the sum of a big divisor and a pseudo-effective divisor. If
$12<t<t_0$, then $tK_{\F}+K_X$ is a convex combination of
$12K_{\F}+K_X$ and $t_0K_{\F}+K_X$, with positive coefficient on
the latter. In either case it is big.
\end{proof}

\begin{corollary}\label{ps:threshold-invariant}
Suppose that $\F$ is of adjoint general type, and let
$\tau=\tau(X,\F)$ be as in \eqref{main:tau-definition}.
Then the following hold.
\begin{enumerate}
\item $\tau\ge1/12$, and $K_{\F}+tK_X$ is big for every real number
 $0<t<\tau$.
\item If $\tau<\infty$, then $K_{\F}+\tau K_X$ is pseudo-effective but
 not big.
\item If $\Kod(X)\ge0$, then $\tau=\infty$.
\item If $(X',\F')$ is a foliated surface with canonical singularities
 birational to $(X,\F)$, then $\tau(X',\F')=\tau(X,\F)$.
\end{enumerate}
\end{corollary}

\begin{proof}
Set $D_t=K_{\F}+tK_X$ and
\[
 I=\{t\ge0:D_t\text{ is pseudo-effective}\}.
\]
The pseudo-effective cone is closed and convex, so $I$ is a closed
interval. By \autoref{ext:psef} and \autoref{ext:chambers}, it
contains $0$ and $1/12$. Thus $\tau\ge1/12$, and $I=[0,\tau]$ if
$\tau<\infty$, while $I=[0,\infty)$ otherwise.

By \autoref{ext:chambers}, $D_{1/13}$ is big. For $0<t\le1/13$,
$D_t$ is a convex combination of $D_{1/13}$ and $D_0$, with
positive coefficient on $D_{1/13}$, and is therefore big. If
$1/13<t<\tau$, choose $u\in I$ with $u>t$. Then $D_t$ is a
convex combination of $D_{1/13}$ and $D_u$, again with positive
coefficient on the big divisor. This proves (i). If $\tau<\infty$,
then $D_\tau$ is pseudo-effective by closedness. It cannot be big,
since the big cone is open and $\tau$ is the supremum of $I$.
This proves (ii).

If $\Kod(X)\ge0$, both $K_{\F}$ and $K_X$ are pseudo-effective.
Thus $D_t$ is pseudo-effective for every $t\ge0$, proving (iii).

Finally, to prove (iv), it is enough to consider a birational
morphism $\pi\colon X'\to X$, since two birational smooth
surfaces admit a common resolution. For every $t\ge0$, we have
\[
 K_{\F'}+tK_{X'}=\pi^*(K_{\F}+tK_X)+\sum_E(a_E+tb_E)E,
\]
where $a_E\ge0$ because $\F$ is canonical, and $b_E\ge1$ because
$X$ is smooth. Hence pseudo-effectivity of $K_{\F}+tK_X$ implies
that of $K_{\F'}+tK_{X'}$. The converse follows by pushing forward
under $\pi$. The two pseudo-effective intervals therefore agree,
and $\tau(X',\F')=\tau(X,\F)$.
\end{proof}

\autoref{main:threshold} follows from \autoref{ext:chambers} and
\autoref{ps:threshold-invariant}(i). The example in
\autoref{ex:boundary} shows that the bound is sharp.

\section{Nonvanishing of adjoint linear systems}\label{nv:nonvanishing}

In this section we prove \autoref{main:nonvanishing} and
\autoref{main:rational-test}. Assume first that $(X,\F)$ is of
adjoint general type. By \autoref{ext:chambers}, $tK_{\F}+K_X$
is big for every $t>12$. We shall use the Zariski decompositions
of these divisors for $12<t<13$.

\subsection{The Zariski decompositions on a common model}

By \eqref{geo:birational-transfer} we may take a reduced resolution.
By \autoref{geo:integer-walls}, the divisors
$tK_{\F}+K_X$, $12<t<13$, have a common model
\[
 X\xrightarrow{\rho} S\xrightarrow{\nu} Y
\]
as in the proof of \autoref{geo:chain-model}. Write
$\Hh=\rho_*\F$, $\G=\nu_*\Hh$ and $H=K_{\Hh}$. The exceptional
locus of $\nu$ consists of disjoint $\Hh$-chains $T$, each with
$q_T\le13$. Put $J=\sum_TJ_T$ and
\begin{equation}\label{nv:endpoints}
 P_t=tH+K_S-J-\sum_T(t-q_T+1)A_T,\qquad 12\le t\le13.
\end{equation}
The formula for the negative part in \autoref{geo:chain-parameters}
shows that these are the nef parts in the open interval. At either
endpoint the displayed class is still nef and orthogonal to the
chains, and the difference $tH+K_S-P_t$ is still effective.
Thus we have the Zariski decompositions also at the endpoints, even
if some coefficients vanish at $12$.

For a $\rho$-exceptional prime $E$, let $a_E,b_E$ be its foliation
and surface discrepancies over $S$. Then $b_E>0$ and
$ta_E+b_E>0$ for $12<t<13$, by the construction of $\rho$.
Taking the limit at $13$ and interpolating with $t=0$ gives
$ta_E+b_E\ge0$ for $0\le t\le13$. Consequently
\begin{equation}\label{nv:lift}
 h^0(X,jK_{\F}+K_X)=h^0(S,jH+K_S)\quad(1\le j\le13),
 \qquad P_{13}^2=\vol(13K_{\F}+K_X)>0.
\end{equation}
Thus we can compute the dimensions of the adjoint systems on $S$
even for $1\le j\le12$.

\subsection{The Riemann--Roch inequalities}

Put
\[
 \chi=\chi(\OO_X),\quad A=H^2,\quad B=H\cdot K_S,\quad
 C=(K_S-J)\cdot K_S.
\]
For a chain $T$ let $r_T$ denote its length. In local formulas we
suppress $T$ and write $x=\alpha_1$, $z=J_1$ and $q=q_T$.
For nonnegative integers $m,n$ with $m\ge12n$, put
\begin{align}
 C_T(m,n)&=(2mn-n^2(q-1))z
   +2\sum_{i=1}^{m-n(q-1)}\lfloor ix\rfloor,\label{nv:local-column}\\
 R_{m,n}&=2\chi+m^2A+(2mn+m)B+(n^2+n)C+\sum_T C_T(m,n).
 \label{nv:two-variable-RR}
\end{align}
In particular,
\[
 R_{j,0}=2\chi+j^2A+jB+2\sum_T\sum_{i=1}^j\lfloor i\alpha_{T,1}\rfloor.
\]

\begin{lemma}\label{nv:comparison}
We have
\begin{align}
 R_{m,n}&=2h^0(X,mK_{\F}+(n+1)K_X)
       &&(n\ge1,\ 12n<m\le13n),\label{nv:exact-mixed}\\
 R_{j,0}&\le 2h^0(X,jK_{\F}+K_X)
       &&(1\le j\le13).\label{nv:one-sided}
\end{align}
\end{lemma}

\begin{proof}
For the first assertion use \eqref{nv:mixed-RR} with
$L=mH+n(K_S-J)$. Indeed,
\[
 H\cdot J_T=-z,\qquad
 J_T^2=K_S\cdot J_T-(q-1)z,
\]
since $J_T\cdot C_{T,i}=e_{T,i}-2-(q-1)\delta_{i1}$.
Expanding $L\cdot(L+K_S)$ gives \eqref{nv:exact-mixed}.
At $m=13n$ the same argument applies by \eqref{nv:endpoints} and
the nonnegative discrepancies over $S$.

For the second assertion put $F_j=\sum_T\lfloor jA_T\rfloor$.
The identity \eqref{nv:rounding-sum} is local to a chain and uses
only $A_T\cdot C_{T,i}=-\delta_{i1}$. Since $H$ has these same
intersections, ordinary Riemann--Roch gives
\[
 2\chi(S,K_S+jH-F_j)=R_{j,0}.
\]
We claim that $H^0(S,F_j-jH)=0$. Otherwise, pushing an effective
representative down to $Y$ gives an effective divisor linearly
equivalent to $-jK_{\G}$. As $K_{\G}$ is pseudo-effective by
\autoref{ext:psef} and pushforward, this divisor is zero. Hence
$jK_{\G}\sim0$ and $jK_{\F}$ is linearly equivalent to a divisor
supported on the exceptional locus of $f=\nu\circ\rho$.

We claim that every pseudo-effective divisor supported on this
exceptional locus is effective. Indeed, its intersection with the
pullback of an ample divisor on
$Y$ is zero. The same is true of both parts of its Zariski
decomposition, so the nef part is numerically trivial by the Hodge
index theorem and the negative part is exceptional. Negative
definiteness then identifies the divisor with its negative part.
Moreover, two linearly equivalent effective exceptional divisors
coincide, and every effective member of a multiple of this class
is exceptional. It follows that $\Kod(\F)=0$. This contradicts the
classification in \cite[Table~1 and Sections~2.6, 6.2]{PS2019},
which excludes Kodaira dimension zero in adjoint dimension two.

Thus Serre duality gives $h^2(S,K_S+jH-F_j)=0$. Since $F_j\ge0$,
\[
 R_{j,0}/2\le h^0(S,K_S+jH-F_j)\le h^0(S,K_S+jH).
\]
Now use \eqref{nv:lift}. This argument does not require $H$ to be big.
\end{proof}

We use two endpoint intersections and a Milnor number estimate.
For $t=12,13$ set
\begin{align}
 U_t&=P_t\cdot H=tA+B+\sum_T X_T(t),&
 X_T(t)&=z+(t-q+1)x,\label{nv:U}\\
 V_t&=P_t^2=t^2A+2tB+C+\sum_T Y_T(t),&
 Y_T(t)&=(2t-q+1)z+(t-q+1)^2x.\label{nv:V}
\end{align}
These formulas follow from \eqref{nv:endpoints}, the identities for
$J_T$ above and $A_T^2=-x$. Their nonnegativity follows from nefness
of $P_t$ and pseudo-effectivity of $H$. Finally, set
\begin{equation}\label{nv:milnor}
 M=12\chi+A-B-C-\sum_T\lambda_T,\qquad
 \lambda_T=r_T+K_S\cdot J_T .
\end{equation}
By Noether's formula and \cite[Proposition~1, p.~575]{Brunella1997},
$M=\mu(\Hh)-\sum_T r_T$. Each chain contains at least $r_T$ singularities
counted with Milnor number, by the tree argument in the proof of
\autoref{ps:smooth-model}. The chains are disjoint, so $M\ge0$.

\subsection{Weighted sums of the Riemann--Roch inequalities}\label{nv:short-check}

Denote by $k$ the number of chains of type $[-2,-2]$, i.e., those
with $(q,d)=(1,3)$, and put $\Delta=\sum_T d_T$. We shall use
the first four inequalities in the following lemma to prove
\autoref{main:nonvanishing}, and the last one to prove
\autoref{main:volume}. The only auxiliary linear system needed is
$|38K_{\F}+4K_X|$.

\begin{lemma}\label{nv:weighted}
For each row of the following tables, set
\begin{equation}\label{nv:weight-form}
 W=-\sum_{j=1}^{12}w_jR_{j,0}
      +pR_{38,3}+hM+aU_{12}+bU_{13}+cV_{12}.
\end{equation}
Then
\begin{equation}\label{nv:bounds}
 W+vV_{13}\le\gamma\chi+\sigma B+\eta k-2\epsilon\Delta .
\end{equation}
\begin{center}
\normalfont\small
\setlength{\tabcolsep}{5pt}
\begin{tabular}{c|rrrrrrrrrrrr}
 & $w_1$ & $w_2$ & $w_3$ & $w_4$ & $w_5$ & $w_6$ & $w_7$ &
 $w_8$ & $w_9$ & $w_{10}$ & $w_{11}$ & $w_{12}$\\ \hline
I   & 114 & 18 & 24 & 51 & 10 & 47 & 20 & 12 & 24 & 31 & 0 & 24 \\
II  & 49 & 1 & 4 & 8 & 0 & 14 & 0 & 3 & 1 & 12 & 0 & 17 \\
III & 108 & 33 & 22 & 56 & 18 & 31 & 28 & 18 & 6 & 33 & 0 & 14 \\
IV  & 44 & 16 & 27 & 14 & 10 & 36 & 4 & 5 & 29 & 8 & 0 & 21 \\
V   & 25 & 24 & 20 & 19 & 14 & 15 & 8 & 8 & 4 & 4 & 1 & 1 \\
\end{tabular}

\medskip
\begin{tabular}{c|rrrrrr|rrrr}
 & $p$ & $h$ & $a$ & $b$ & $c$ & $v$ & $\gamma$ & $\sigma$ & $\eta$ & $\epsilon$\\ \hline
I   & 0 & 64 & 176 & 32 & 0 & 64 & 18 & 0 & 0 & 0 \\
II  & 1 & 18 & 174 & 6 & 0 & 6 & 0 & 48 & 0 & 0 \\
III & 5 & 61 & 7 & 284 & 0 & 1 & 8 & $-46$ & 30 & 0 \\
IV  & 3 & 38 & 214 & 118 & 0 & 2 & 34 & 4 & $-36$ & 0 \\
V   & 0 & 28 & 0 & 56 & 84 & $-56$ & 50 & 0 & 0 & 1 \\
\end{tabular}
\end{center}
\end{lemma}

\begin{proof}
We obtained the weights by linear and integer programming.
Substituting \eqref{nv:two-variable-RR}
and \eqref{nv:U}--\eqref{nv:milnor} into \eqref{nv:bounds}, we
see that the coefficients of $(\chi,A,B,C)$ on the left are
$(\gamma,0,\sigma,0)$ in each row.
For instance, the coefficient of $C$ is $12p-h+c+v=0$.

It remains to compare the terms from one chain. Put
$\ell=z+1$, $\xi=\xi_1$ and $F_u(x)=\sum_{i=1}^u\lfloor ix\rfloor$.
By \autoref{geo:chain-parameters},
\begin{equation}\label{nv:residues}
 1\le q\le13,\qquad d>q,\qquad 1\le\ell\le q,\qquad
 \ell d-q\xi=1,\qquad x=\frac{\xi}{d}.
\end{equation}
In particular, $q,d$ determine $\ell$ and $\xi$ uniquely. For the
Milnor term we have
\begin{equation}\label{nv:lambda}
 \lambda_T=q-\ell+\sum_i(3-e_i).
\end{equation}
Indeed, $J_i=q\alpha_i+\mu_i/d-1$. Multiply by $e_i-2$ and sum,
using \eqref{geo:chain-intersections} and
$\sum_i(e_i-2)\mu_i=q-1$.

Write $\delta=1$ for $(q,d)=(1,3)$ and $\delta=0$ otherwise.
Set $u=41-3q$, $y=13-q$ and
\[
 D=ay+b(y+1)+cy^2+v(y+1)^2,\qquad
 L=p(237-9q)+a+b+c(25-q)+v(27-q).
\]
The contribution of the chain to the right side of
\eqref{nv:bounds} minus its contribution to the left is
\begin{equation}\label{nv:slack}
\begin{split}
 S(q,d)={}&\eta\delta-2\epsilon d+h\lambda_T-Lz-Dx\\
           &+2\sum_{j=1}^{12} w_j F_j(x)-2pF_u(x).
\end{split}
\end{equation}

\smallskip
\noindent\emph{Reduction to small determinants.}
We claim that $S(q,d+q)\ge S(q,d)$ whenever $d+q\ge17$.
Appending a $(-2)$-curve gives determinant $2d-\mu_r=d+q$
and leaves $q$ unchanged. Thus $\ell$ is unchanged,
$\lambda_T$ increases by one, and $x$ becomes
\[
 x'=\frac{\xi+\ell}{d+q}=x+\frac1{d(d+q)}.
\]
The difference $F_u(x')-F_u(x)$ counts lattice points $(i,j)$ with
$1\le i\le u$ and $ix<j\le ix'$. Since the vectors
$(d,\xi)$ and $(d+q,\xi+\ell)$ have determinant one, each such
point is uniquely of the form
\[
 A'(d,\xi)+B'(d+q,\xi+\ell),\qquad
 A'\in\ZZ_{\ge0},\quad B'\in\ZZ_{\ge1}.
\]
If $A'+B'\ge3$, then $i\ge3d+q\ge51-2q>u$.
Thus there are at most three points, corresponding to
$(A',B')=(0,1),(1,1),(0,2)$. Since the other floor sums are
nondecreasing and $\delta$ is unchanged, we obtain
\[
 S(q,d+q)-S(q,d)\ge h-2\epsilon q-6p-\frac{D}{d(d+q)}.
\]
Here $d(d+q)\ge17(y+4)$ and $0\le y\le12$. In rows I--IV,
$c=\epsilon=0$, so
\[
 \frac{D}{d(d+q)}
 \le\frac{12a+13b+169v}{272}\le h-6p.
\]
The first inequality follows by monotonicity in $y$ of
$y/(y+4)$, $(y+1)/(y+4)$ and $(y+1)^2/(y+4)$.
In row V, $D=28y(y-2)$, so $D/[d(d+q)]\le 2(y+1)=h-2q$.
This proves the claim.

\smallskip
\noindent\emph{The remaining determinants.}
It suffices to take
\[
 q<d\le\max\{16,2q\},\qquad \gcd(q,d)=1,
\]
since every larger determinant can be reduced by $q$. The table
gives the number of such $d$ and the minimum of the integer
$dS(q,d)$ in each row.
\begin{center}
\small
\setlength{\tabcolsep}{4pt}
\begin{tabular}{c|rrrrrrrrrrrrr}
$q$ & 1 & 2 & 3 & 4 & 5 & 6 & 7 & 8 & 9 & 10 & 11 & 12 & 13\\ \hline
$\#d$ & 15 & 7 & 9 & 6 & 9 & 3 & 8 & 4 & 6 & 4 & 10 & 4 & 12\\ \hline
I   & 0 & 148 & 0 & 4 & 4 & 124 & 222 & 162 & 0 & 80 & 320 & 336 & 800\\
II  & 0 & 114 & 74 & 0 & 0 & 154 & 174 & 84 & 2 & 20 & 24 & 24 & 240\\
III & 0 & 12 & 0 & 0 & 8 & 62 & 0 & 268 & 28 & 4 & 193 & 214 & 401\\
IV  & 0 & 62 & 0 & 4 & 2 & 62 & 228 & 46 & 0 & 130 & 94 & 36 & 412\\
V   & 0 & 0 & 0 & 0 & 0 & 0 & 16 & 12 & 36 & 48 & 72 & 54 & 0\\
\end{tabular}
\end{center}
We give the details of the computation. For each of the $97$ pairs
$(q,d)$, take $\ell$
with $\ell d\equiv1\bmod q$ in \eqref{nv:residues}, and put
$\xi=(\ell d-1)/q$. Starting with $(s,t)=(d,\xi)$, record
$e=\lceil s/t\rceil$ and replace $(s,t)$ by $(t,et-s)$ until
$t=0$. This gives the $e_i$ in \eqref{nv:lambda} by the recursion
for $\xi_i$. Starting with $F_0=0$, form
\[
 F_i=F_{i-1}+\lfloor i\xi/d\rfloor
 \quad(1\le i\le\max\{12,u\}).
\]
For a shorter computation, use
$F_{i+d}=F_i+i\xi+((d+1)\xi-d+1)/2$,
since multiplication by $\xi$ permutes the residues modulo $d$.
Substitute in \eqref{nv:slack}, multiplying by $d$ so that $dx=\xi$.
For example, $(q,d)=(3,5)$ gives $(e_1,e_2)=(2,3)$,
$x=3/5$, $z=1$, $\lambda_T=2$ and $F_{32}=304$. The five values
of $dS$ are $(2,74,0,0,0)$. For $(q,d)=(1,3)$ all five vanish.
The nonnegative minima prove \eqref{nv:bounds}.
\end{proof}

\subsection{Moving curves and the canonical system}\label{nv:completion}

If all the linear systems in \autoref{main:nonvanishing} were
empty, the first inequality of \autoref{nv:weighted} would give
$V_{13}\le9\chi/32$. To exclude this possibility when $\chi\ge3$,
we first study the intersections of $P_{13}$ with moving curves.

Let $\Pi$ denote orthogonal projection away from the chains, so that
$\Pi(D)-D$ is supported on the chains and $\Pi(D)\cdot C_{T,i}=0$.
Explicitly,
\[
 \Pi(D)=D+\sum_T\sum_{i,j}(M_T^{-1})_{ij}(D\cdot C_{T,i})C_{T,j}.
\]
For every component $C$ of a chain we have $\Pi(C)=0$. For any
other irreducible curve $C$, the divisor $\Pi(C)-C$ is effective
by positivity of the entries of $M_T^{-1}$. Thus $\Pi$ preserves
pseudo-effectivity. Since $\Pi$ is self-adjoint with respect to the
intersection pairing, it also preserves nefness.
In particular $P_{13}=\Pi(13H+K_S)$.

\begin{lemma}\label{nv:moving}
Let $F$ be an integral curve moving in a family covering $S$.
If $13H+K_S-F$ is pseudo-effective, then
\[
 V_{13}\ge P_{13}\cdot F\ge\frac{11}{15}.
\]
If $K_S$ is pseudo-effective, the second lower bound improves to
$13/14$.
\end{lemma}
\begin{proof}
Put $P=P_{13}$ and $\widehat F=\Pi(F)$. Both $F$ and $\widehat F$
are nef, and $P-\widehat F$ is pseudo-effective. Hence
\[
 V_{13}\ge P\cdot F=P\cdot\widehat F\ge\widehat F^2\ge F^2\ge0.
\]
Moreover $P\cdot F>0$ since $P$ is big. Write
$s_{T,i}=F\cdot C_{T,i}\in\ZZ_{\ge0}$ and
$L=\sum_{T,i}\alpha_{T,i}s_{T,i}$. The inverse-matrix formula gives
\[
 \widehat F^2-F^2
 =\sum_{T,i,j}(M_T^{-1})_{ij}s_{T,i}s_{T,j}
 \ge\sum_{T,i}\mu_{T,i}\alpha_{T,i}s_{T,i}^2\ge L .
\]
Now $H\cdot F$ is a nonnegative integer and
$\Pi(H)\cdot F=H\cdot F-L\ge0$. If $H\cdot F=0$, then $L=0$,
so $F$ is disjoint from the chains and $P\cdot F=K_S\cdot F$
is a positive integer. Otherwise
\[
 P\cdot F=13(H\cdot F-L)+K_S\cdot F+\sum_{T,i}\beta_{T,i}s_{T,i}
 \ge13(1-\widehat F^2)+K_S\cdot F.
\]
Adjunction gives $K_S\cdot F\ge-2-F^2$, whence
$P\cdot F\ge11-14(P\cdot F)$. When $K_S$ is pseudo-effective we
instead have $K_S\cdot F\ge0$, giving $P\cdot F\ge13-13(P\cdot F)$.
\end{proof}

\begin{corollary}\label{nv:canonical-moves}
If $\chi\ge3$, then $V_{13}>9\chi/32$.
\end{corollary}
\begin{proof}
We have $p_g(S)\ge\chi-1\ge2$. If the canonical map has
two-dimensional image, then $p_g(S)\ge3$ and $S$ is of general type.
By monotonicity of volume and Noether's inequality on the minimal
model \cite{BHPV2004},
\[
 V_{13}\ge\vol(K_S)\ge2p_g(S)-4>9\chi/32.
\]
For the last inequality use $\chi\le p_g(S)+1$.

Otherwise the canonical system is composed with a pencil. Resolving
its base points and taking the Stein factorization, a general
canonical divisor on $S$ is a sum of a fixed divisor and $l$ moving
integral curves, with $l\ge p_g(S)-1$. Indeed, $l$ is the degree
of a line bundle on the base curve with at least $p_g(S)$ sections.
Each such curve $F$ satisfies the hypothesis of \autoref{nv:moving}
since $H$ is pseudo-effective and $K_S-F$ is effective up to linear
equivalence. Thus
\[
 V_{13}=P_{13}\cdot(13H+K_S)\ge P_{13}\cdot K_S
 \ge\frac{13}{14}(\chi-2)>\frac9{32}\chi .
\]
\end{proof}

\Needspace{7\baselineskip}
\begin{proof}[Proof of \autoref{main:nonvanishing}]
Suppose that $h^0(X,jK_{\F}+K_X)=0$ for all
$j\in\{1,\ldots,10,12\}$. By \autoref{nv:comparison} we have
$R_{j,0}\le0$ for these $j$ and $R_{38,3}\ge0$. In rows I--IV of
\autoref{nv:weighted}, $w_{11}=0$ and all the coefficients in
\eqref{nv:weight-form} other than the $-w_j$ are nonnegative.
Thus $W\ge0$ in these four rows. Writing $V=V_{13}>0$, we obtain
\[
 \begin{aligned}
 64V&\le18\chi, & 6V&\le48B,\\
 V&\le8\chi-46B+30k, & 2V&\le34\chi+4B-36k .
 \end{aligned}
\]
The first inequality and \autoref{nv:canonical-moves} give
$1\le\chi\le2$. The second gives $B\ge1$ since $B$ is integral.
The last two inequalities now yield
\[
 30(k-B)\ge V+16B-8\chi>0,\qquad
 36(k-B)\le34\chi-32B-2V<36.
\]
Thus $B<k<B+1$, contradicting integrality of $k$.
Sharpness follows from \autoref{ex:sharp-nonvanishing}.
\end{proof}

\Needspace{6\baselineskip}
\begin{proof}[Proof of \autoref{main:rational-test}]
By the canonical discrepancy formulas and
\eqref{geo:birational-transfer}, the section spaces are
unchanged on a reduced resolution.

If $\F$ is a rational fibration, resolve its first integral and
let $F$ be a general fiber. Then
\[
 K_{\F}\cdot F=K_X\cdot F=-2.
\]
For $m>0$ and $n\ge0$, the divisor $mK_{\F}+nK_X$ has
intersection $-2(m+n)<0$ with the nef fiber class, so it has no section.

Conversely, if $\F$ is not a rational fibration,
\autoref{criterion:classification} gives either a section of
$jK_{\F}$ for some $j\in\{8,10,12\}$ or a foliation of adjoint general
type. In the latter case \autoref{main:nonvanishing} gives a
section of one of the eleven systems in the second line.
\end{proof}

\section{A volume bound from an effective adjoint divisor}
\label{vol:section}

In \cite{Manuscript} we studied the intersections of the nef part
of $K_{\F}$ with the components of an effective canonical divisor.
We apply the same method to an effective adjoint divisor
$mK_{\F}+nK_X$. The estimates for invariant curves will also be
used in \autoref{anchor:section}.

\begin{theorem}\label{vol:effective-adjoint}
Let $X$ be a smooth projective complex surface and let $\F$ be a
foliation with canonical singularities. Let $m,n$ be positive integers
such that $m>5n$ and $m/n\notin\ZZ$.  Suppose that
\[
 D_X=mK_{\F}+nK_X
\]
is big and $h^0(X,D_X)>0$. Put
\begin{equation}\label{vol:constant}
\begin{split}
 c(m,n)=\min\Biggl\{&\frac1{m+2},\quad
 \frac{n}{2(m+n+1)},\\
 &\frac{m-3n}{2(\lceil m/n\rceil+1)(m+1)},\quad
 \frac{m-4n}{4(m+1)}\Biggr\}.
\end{split}
\end{equation}
Then
\begin{equation}\label{vol:main-bound}
 \vol(D_X)\ge c(m,n)
 \ge\frac{5}{14(m+1)}
 >\frac1{3(m+1)}.
\end{equation}
\end{theorem}

By \eqref{geo:birational-transfer} and \autoref{geo:chain-model}
we may work on the smooth model $S$ with induced foliation $\Hh$.
The spaces of sections and the volume are unchanged. The negative
part is supported on disjoint $\Hh$-chains, and $\Hh$ is reduced
in a neighborhood of these chains. By \autoref{ext:psef}, $K_{\F}$
is pseudo-effective. The same holds for its pushforward $K_{\Hh}$.

\subsection{The effective adjoint divisor}

Choose an effective integral divisor
$D\in|mK_{\Hh}+nK_S|$, and write its Zariski decomposition as
\[
 D=P+N.
\]
Write also
\[
 D=D_N+D',\qquad D'=\sum_A m_AA,
\]
where $D_N$ is supported on $N$, $D'$ has no component in
$\Supp(N)$, and $m_A$ is a positive integer.

Fix a chain $T=C_1+\cdots+C_r$ in $\Supp(N)$, with the notation
of \autoref{geo:section}. Let $a_j$ and $b_j$ be the coefficients
of $D$ and $N$ along $C_j$, respectively, and put
$s_j=D'\cdot C_j$. Let $\mathbf a=(a_j)^t$,
$\mathbf b=(b_j)^t$ and $\mathbf s=(s_j)^t$ be the corresponding
column vectors.

\begin{lemma}\label{vol:effective-nef}
One has $P=D-N\ge0$. On each chain,
\begin{equation}\label{vol:chain-equations}
 b_j=m\alpha_j-n\beta_j,\qquad
 \mathbf a-\mathbf b=M_T^{-1}\mathbf s.
\end{equation}
Furthermore,
\begin{equation}\label{vol:chain-numerators}
 q_T\le\lceil m/n\rceil,\qquad
 u_T=m-n(q_T-1)\in\{1,\ldots,m\},\qquad
 b_r=\frac{u_T}{d_T},
\end{equation}
and
\begin{equation}\label{vol:diagonal-bound}
 (M_T^{-1})_{jj}\ge\frac1{e_j}
 \ge\frac1{\lceil m/n\rceil+1}.
\end{equation}
\end{lemma}
\begin{proof}
The discrepancy formulas give $b_j=m\alpha_j-n\beta_j$, while
$P\cdot C_j=0$ gives $M_T(\mathbf a-\mathbf b)=\mathbf s$.
Since $\mathbf s\ge0$ and $M_T^{-1}$ has positive entries, $P=D-N\ge0$.
\autoref{geo:chain-parameters} gives \eqref{vol:chain-numerators}.
Its identity
$q_T=1+\sum_j(e_j-2)\mu_j$ implies
$e_j\le q_T+1\le\lceil m/n\rceil+1$.
The Schur complement of the positive definite matrix $M_T$
gives $(M_T^{-1})_{jj}\ge1/e_j$, proving
\eqref{vol:diagonal-bound}.
\end{proof}

Since $P\cdot N=P\cdot D_N=0$, we have
\begin{equation}\label{vol:effective-sum}
 P^2=P\cdot D'=\sum_A m_A(P\cdot A).
\end{equation}
We bound the summands separately for invariant and non-invariant
components of $D'$. We also use Mumford's numerical pullback along the
chains \cite[Section~II(b), p.~17]{Mumford1961}.
For an irreducible curve $A$ not contained in
$\Supp(N)$, define
\begin{equation}\label{vol:numerical-pullback}
 \widehat A
 =A+\sum_T\sum_{i,j}(M_T^{-1})_{ji}
                   (A\cdot C_{T,i})C_{T,j}.
\end{equation}
Thus $\widehat A-A$ is supported on $N$ and
$\widehat A\cdot C_{T,j}=0$ for all chain components, which
determines $\widehat A$ uniquely.

\begin{lemma}\label{vol:numerical-intersections}
For curves $A,A'$ not contained in $\Supp(N)$,
\begin{align}
 \widehat A\cdot\widehat{A'}
 &=A\cdot A'+\sum_T\sum_{i,j}(M_T^{-1})_{ij}
             (A\cdot C_{T,i})(A'\cdot C_{T,j}),
 \label{vol:pullback-intersections}\\
 K_{\Hh}\cdot\widehat A
 &=K_{\Hh}\cdot A-\sum_T\sum_j\alpha_{T,j}(A\cdot C_{T,j}),
 \label{vol:pullback-foliation}\\
 K_S\cdot\widehat A
 &=K_S\cdot A+\sum_T\sum_j\beta_{T,j}(A\cdot C_{T,j}).
 \label{vol:pullback-surface}
\end{align}
In particular, $\widehat A\cdot\widehat{A'}\ge0$ when $A\ne A'$,
and
\begin{equation}\label{vol:pullback-effective}
 P=\sum_A m_A\widehat A,\qquad P\cdot\widehat A=P\cdot A.
\end{equation}
\end{lemma}
\begin{proof}
The three intersection formulas follow from
\eqref{vol:numerical-pullback},
$K_{\Hh}\cdot C_{T,j}=-\delta_{j1}$, and
$K_S\cdot C_{T,j}=e_{T,j}-2$.
The last assertions follow from positivity of $M_T^{-1}$,
\eqref{vol:chain-equations}, and $P\cdot C_{T,j}=0$.
\end{proof}

\subsection{Invariant components}

For an invariant irreducible curve $I$, let
$\nu:\widetilde I\to I$ be its normalization, of genus $g$.
The restricted tangent field induces a nonzero homomorphism
\[
 \nu^*T_{\Hh}\longrightarrow T_{\widetilde I}.
\]
Its zero divisor has local multiplicities $h_p\ge0$, supported over
the singularities of the curve or of the foliation, and adjunction on
the normalization \cite{Brunella2015} gives
\begin{equation}\label{vol:normalized-adjunction}
 K_{\Hh}\cdot I=2g-2+\sum_p h_p.
\end{equation}

\begin{proposition}\label{vol:invariant-components}
Let $I$ be an invariant component of $D'$. If $P\cdot I>0$, then
\[
 P\cdot I\ge\frac1{m+2}.
\]
If $P\cdot I=0$, then $I$ is a smooth rational $(-2)$-curve of one
of the following types.
\begin{enumerate}
\item $I$ meets no chain in $\Supp(N)$, and the total index on its
normalization is two.
\item $I$ meets two chains, each consisting of a single $(-2)$-curve,
and the total index away from these intersections is one.
\end{enumerate}
\end{proposition}
\begin{proof}
Suppose first that $I^2\ge0$. By the Hodge index theorem
$P\cdot I>0$. In $P=D-N$, a positive self-intersection or an intersection
with another component of $D'$ contributes at least one to $P\cdot I$,
and if $I$ meets $C_j$ on a chain $T$, then
\eqref{vol:chain-equations} gives
$a_j-b_j\ge m_I(M_T^{-1})_{jj}\ge1/(\lceil m/n\rceil+1)$. In all cases
$P\cdot I\ge1/(\lceil m/n\rceil+1)\ge1/(m+2)$, so we may assume
$I^2<0$.

An invariant component of $D'$ meets an $\Hh$-chain only at its last
component, transversely at the singular point at that end of the chain,
with index one on the normalization
\cite[Lemma~2.3 and its proof]{Manuscript}. Let
$k$ be the number of such intersections, with chains $T_1,\ldots,T_k$,
$d_i=d_{T_i}$ and $u_i=u_{T_i}$, and let $s$ be the total index on the
normalization elsewhere. Since $\Hh$ is reduced near each chain,
\eqref{vol:normalized-adjunction}, surface adjunction and
\eqref{vol:chain-numerators} give
\begin{equation}\label{vol:invariant-general}
 P\cdot I=m(2g-2+k+s)+n(2p_a(I)-2-I^2)
       -\sum_{i=1}^k\frac{u_i}{d_i}.
\end{equation}
Since $u_i/d_i\le m/2$, the value is at least $n$ when $g\ge1$.
For $g=0$, it becomes
\begin{equation}\label{vol:invariant-rational}
 P\cdot I=m(k+s-2)+n(2p_a(I)-I^2-2)
       -\sum_{i=1}^k\frac{u_i}{d_i}.
\end{equation}

When the restricted tangent field has no zeros away from the chains
($s=0$), the curve $I$ is smooth since any singularity of $I$
would give a positive index on the normalization away from the chains. The
Camacho--Sad indices of \cite[Lemma~2.3]{Manuscript} give
$-I^2=\sum_i\mu_{r_i}/d_i$, and substitution yields
\begin{equation}\label{vol:orbifold}
 P\cdot I=(m+n)\left(k-2-\sum_i\frac1{d_i}\right).
\end{equation}
Whenever the expression in parentheses is positive, it is at least
$1/42$. Indeed, for $k=3$ the minimum is attained at $(2,3,7)$.
For $k=4$ and $k\ge5$ the corresponding lower bounds are $1/6$
and $1/2$, respectively. To see that $P\cdot I>0$, note that
$(M_{T_i}^{-1})_{r_ir_i}=\mu_{r_i}/d_i$ and $I$ meets
each $T_i$ once, at its last component. Thus
\autoref{vol:numerical-intersections} gives
\[
 \widehat I^2=I^2+\sum_i\frac{\mu_{r_i}}{d_i}=0.
\]
As $\widehat I$ is a nonzero effective $\QQ$-divisor, it is not
numerically trivial, and $P\cdot\widehat I=P\cdot I$. Since $P$ is nef
and big, the Hodge index theorem gives $P\cdot I>0$.

It remains to consider curves with some index away from the chains,
so $s\ge1$. Using $2p_a(I)-I^2\ge1$ and $u_i/d_i\le m/2$ in
\eqref{vol:invariant-rational}, we obtain
\[
 P\cdot I\ge\frac m2(k+2s-4)-n.
\]
Thus $k+2s\ge5$ already gives the bound $P\cdot I\ge m/2-n$.
It remains to consider $k=0$ with $s=1,2$ and $k=1,2$ with $s=1$.

A curve disjoint from the chains ($k=0$) has integral $P$-degree,
so a positive degree is at least one. Zero degree would require
\[
 2p_a(I)-I^2=2+(2-s)m/n.
\]
Since $m/n\notin\ZZ$, only $s=2$ is possible. We then have
$2p_a(I)-I^2=2$, so $I^2<0$ forces $I$ to be a smooth rational
$(-2)$-curve. This is the first zero-degree configuration in the
statement.

For a curve meeting just one chain $T$, we have $s=1$ and
\[
 P\cdot I=n(2p_a(I)-I^2-2)-\frac{u_T}{d_T}.
\]
Here integrality gives a lower bound without requiring a bound on
the determinant. A positive degree is at least $1/d_T\ge1/m$ for
$d_T\le u_T\le m$. For $d_T>u_T$, the integral term is at least
one, giving
\[
 P\cdot I\ge1-\frac{u_T}{d_T}
 \ge\frac1{u_T+1}\ge\frac1{m+1}.
\]
Zero degree is impossible, since it would force
\[
 m/n=(2p_a(I)-I^2-2)d_T+(q_T-1)\in\ZZ,
\]
contrary to the hypothesis.

For a curve meeting two chains, again $s=1$. The estimate
$P\cdot I\ge n$ applies whenever $2p_a(I)-I^2\ge3$, leaving only
smooth rational $(-2)$- and $(-1)$-curves. For a $(-2)$-curve,
\[
 P\cdot I=m-\frac{u_1}{d_1}-\frac{u_2}{d_2}.
\]
This vanishes precisely when both chains consist of a single
$(-2)$-curve, giving the second zero-degree configuration. Otherwise
one determinant is at least three, so the corresponding fraction is
at most $m/3$ and $P\cdot I\ge m/6$.

For a $(-1)$-curve the degree is instead
$m-n-u_1/d_1-u_2/d_2$. Determinants both at least three give the
lower bound $m/3-n$, while a pair $(2,d)$ with $d\ge4$ gives
$m/4-n$. The pair $(2,2)$ would give $-n$, contrary to nefness.
For the remaining pair $(2,3)$, the chain of determinant
three is $[-3]$ or $[-2,-2]$, giving $(m-4n)/6$ or $(m-6n)/6$,
respectively. Positive values are at least $1/6$, and, since $m>5n$,
vanishing would require $m=6n$, again excluded by $m/n\notin\ZZ$.

All the positive lower bounds obtained above are at least
$1/(m+2)$ because $m>5n$. Zero degree occurs only in the two
configurations identified above, which proves the proposition.
\end{proof}

\subsection{Non-invariant components}

To prove \autoref{vol:effective-adjoint}, suppose, to the contrary, that
\begin{equation}\label{vol:small-volume}
 0<P^2<c(m,n).
\end{equation}
By \eqref{vol:effective-sum} and
\autoref{vol:invariant-components}, every invariant
component $I$ of $D'$ satisfies $P\cdot I=0$. We retain this
assumption until the end of the proof.

\begin{proposition}\label{vol:non-invariant-components}
Under \eqref{vol:small-volume}, every non-invariant component of
$D'$ is a smooth rational curve of negative self-intersection,
disjoint from $\Sing(\Hh)$ and everywhere transverse to $\Hh$.
Distinct non-invariant components of $D'$ are disjoint.
\end{proposition}
\begin{proof}
Let $A$ be non-invariant, of multiplicity $a=m_A$ in $D'$, and
write $D=aA+R$. The tangency formula and surface adjunction give
\begin{equation}\label{vol:transverse-first}
\begin{split}
 (a+m+n)(P\cdot A)
 ={}&am\,\tang(\Hh,A)+an(2p_a(A)-2)\\
 &+(m+n)(R\cdot A)-(a+m+n)(N\cdot A).
\end{split}
\end{equation}
If $A\cdot C_j\ge1$ on a chain $T$, the chain equations show
\begin{align}
 &[(m+n)a_j-(a+m+n)b_j](A\cdot C_j) \notag\\
 &\qquad\ge a(A\cdot C_j)\{m(\mu_j-1)\alpha_j+
                   n(\mu_j\alpha_j+\beta_j)\} \notag\\
 &\qquad\ge \frac{an}{2}(A\cdot C_j).\label{vol:contact-positive}
\end{align}
For the second inequality use
\[
 \mu_j\alpha_j+\beta_j
 =1+\frac{(\mu_j-1)(\xi_j-1)-1}{d_T}\ge1-\frac1{d_T}.
\]
Every term from another component of $D'$ in
\eqref{vol:transverse-first} is nonnegative.

If $p_a(A)\ge1$ and $P\cdot A>0$, some term is positive and
$a(P\cdot A)\ge n/(2(m+n+1))$. If $p_a(A)=0$ and $\tang(\Hh,A)\ge1$,
then $a(P\cdot A)\ge(m-2n)/(m+n+1)$, using
$a^2/(a+m+n)\ge1/(m+n+1)$. For $p_a(A)\ge2$, or $p_a(A)\ge1$ with
$\tang(\Hh,A)>0$, the right side of \eqref{vol:transverse-first} is
strictly positive. If $p_a(A)=1$, $\tang(\Hh,A)=0$ and $P\cdot A=0$,
then $A$ meets no chain and no other component of $D'$, so
$P\cdot A=(D-N)\cdot A=aA^2=0$. This contradicts the Hodge index
theorem, which gives $A^2<0$ since $P$ is nef and big with
$P\cdot A=0$.

Hence $p_a(A)=0$ and $\tang(\Hh,A)=0$, so $A$ is smooth rational,
avoids $\Sing(\Hh)$, and is everywhere transverse to $\Hh$ by the
local tangency formula of \cite{Brunella2015}. We claim that $A^2<0$. Otherwise
$A$ would be nef. If $A^2>0$, this would contradict $K_{\Hh}\cdot A=-A^2$ and pseudo-effectivity of
$K_{\Hh}$. If $A^2=0$, then $D\cdot A=-2n<0$, contrary to $D\ge0$.

Finally, suppose that distinct non-invariant components $A,B$ of $D'$
intersect, with multiplicities $a,b$. Add \eqref{vol:transverse-first}
for $A$ and for $B$. The mutual intersection terms give
$(m+n)(a+b)(A\cdot B)$, the genus terms give $-2n(a+b)$, and all other
contributions are nonnegative by \eqref{vol:contact-positive}. Since
$a+m+n\le a(m+n+1)$ and every summand of \eqref{vol:effective-sum} is
nonnegative, we obtain
\[
 \begin{aligned}
 (m+n+1)P^2
 &\ge(a+m+n)(P\cdot A)+(b+m+n)(P\cdot B)\\
 &\ge\bigl((m+n)(A\cdot B)-2n\bigr)(a+b)
 \ge2(m-n),
 \end{aligned}
\]
contrary to \eqref{vol:small-volume}.
\end{proof}

\subsection{Chains meeting non-invariant components}

Assume \eqref{vol:small-volume}. We determine how non-invariant
components of $D'$ meet the chains, using their numerical pullbacks.

\begin{lemma}\label{vol:transverse-identity}
Let $A$ be a non-invariant component of $D'$, of multiplicity $a$.
Then
\[
 \widehat A^2+K_{\Hh}\cdot\widehat A\ge0,
\]
and
\begin{equation}\label{vol:transverse-second}
\begin{split}
 (m+a)(P\cdot A)
 ={}&am(\widehat A^2+K_{\Hh}\cdot\widehat A)
       +an(K_S\cdot\widehat A)\\
    &+m\sum_{A'\ne A}m_{A'}(\widehat A\cdot\widehat{A'}).
\end{split}
\end{equation}
Here the sum runs over the other components of $D'$.
\end{lemma}
\begin{proof}
By \autoref{vol:non-invariant-components}, $\tang(\Hh,A)=0$,
so $A^2+K_{\Hh}\cdot A=0$. By
\autoref{vol:numerical-intersections}, the diagonal contributions to
$\widehat A^2+K_{\Hh}\cdot\widehat A$ are
\[
 (A\cdot C_{T,j})\bigl((A\cdot C_{T,j})\mu_{T,j}-1\bigr)
       \alpha_{T,j}\ge0,
\]
and the off-diagonal terms are nonnegative. Since
$D\sim mK_{\Hh}+nK_S$ and $P=\sum_{A'}m_{A'}\widehat{A'}$,
\[
 P\cdot A=m(K_{\Hh}\cdot\widehat A)+n(K_S\cdot\widehat A)
 =a\widehat A^2+\sum_{A'\ne A}m_{A'}(\widehat A\cdot\widehat{A'}).
\]
Multiplying the first expression for $P\cdot A$ by $a$ and the second
by $m$, then adding, gives \eqref{vol:transverse-second}.
\end{proof}

\begin{lemma}\label{vol:chain-meetings}
Every non-invariant component $A$ of $D'$ has self-intersection
$-1$ or $-2$. If $A$ meets a chain $T$, then it meets only its
first component $C_{T,1}$, transversely at one point.
\end{lemma}
\begin{proof}
Since $K_S\cdot\widehat A=-A^2-2+
\sum_{T,j}\beta_{T,j}(A\cdot C_{T,j})$, the right-hand side of
\eqref{vol:transverse-second} is at least $an$ when $A^2\le-3$.
Hence $a(P\cdot A)\ge n/(m+1)$, contrary to
\eqref{vol:effective-sum} and \eqref{vol:small-volume}.
Thus $A^2=-1$ or $-2$.

Suppose $A$ meets $C_j$ with $j\ge2$ on a chain $T$, so $\mu_j\ge2$.
The contribution of this intersection to
$m(\widehat A^2+K_{\Hh}\cdot\widehat A)
 +n\sum_{T,i}\beta_{T,i}(A\cdot C_{T,i})$
is at least $m(\mu_j-1)\alpha_j+n\beta_j$, and
$\xi_j+\mu_j\le3(\mu_j-1)\xi_j$ gives
\begin{equation}\label{vol:deep-contact}
\begin{split}
 m(\mu_j-1)\alpha_j+n\beta_j-n
 &\ge(m-3n)(\mu_j-1)\alpha_j\\
 &\ge\frac{m-3n}{2(\lceil m/n\rceil+1)}.
\end{split}
\end{equation}
The last step uses $(\mu_j-1)\alpha_j\ge\mu_j\alpha_j/2$ and
\eqref{vol:diagonal-bound}. If instead $A\cdot C_1\ge2$, the
contribution is at least $2m\alpha_1+2n\beta_1$, and
\[
 2m\alpha_1+2n\beta_1-n
 =2(m-n)\alpha_1+n(1-2/d_T)
 \ge\frac{2(m-n)}{\lceil m/n\rceil+1}.
\]
Even for $A^2=-1$, equation \eqref{vol:transverse-second} then gives
\[
 a(P\cdot A)\ge
 \frac{m-3n}{2(\lceil m/n\rceil+1)(m+1)},
\]
contrary to \eqref{vol:small-volume}. So every intersection lies on
the first component with intersection number one, and transversality
follows from \autoref{vol:non-invariant-components}.
\end{proof}

\begin{lemma}\label{vol:no-mixed-chains}
A non-invariant component of $D'$ meets no invariant component
of $D'$, and no chain meets both kinds of components.
\end{lemma}
\begin{proof}
Let $A$ have multiplicity $a$, and let $I$ be an invariant component
of $D'$ of multiplicity $m_I$. By
\autoref{vol:invariant-components}, $P\cdot I=0$ and $I$ is
one of the two configurations described there.

If $I$ meets no chain, intersecting $P=D-N$ with $I$ gives
$2m_I=\sum_{A'\ne I}m_{A'}(A'\cdot I)$, so an intersection with $A$
forces $m_I\ge a/2$.

If $I$ meets two chains, each consisting of a single $(-2)$-curve, let
$s_1,s_2$ be their intersection numbers with $D'-m_II$.
Their coefficients in $D$ are
$m/2+(m_I+s_i)/2$, and intersecting $D$ with $I$, using
$K_{\Hh}\cdot I=1$ and $K_S\cdot I=0$, gives
$m_I=(D'-m_II)\cdot I+(s_1+s_2)/2$. Thus $m_I\ge a/2$ if $A$ and $I$
meet the same chain, which contributes $1/2$ to
$\widehat A\cdot\widehat I$. A direct intersection gives a larger
bound. In either configuration such an intersection implies
\[
 \sum_{A'\ne A}m_{A'}(\widehat A\cdot\widehat{A'})\ge\frac a4.
\]
Since $A^2\le-1$, equation \eqref{vol:transverse-second} yields
\[
 a(P\cdot A)\ge\frac{m-4n}{4(m+1)},
\]
contrary to \eqref{vol:small-volume}.
\end{proof}

\begin{lemma}\label{vol:one-component-per-chain}
Every chain in $\Supp(N)$ meets at most one non-invariant
component of $D'$.
\end{lemma}
\begin{proof}
Suppose that a chain $T$ meets distinct non-invariant components
$A,A'$ of $D'$, of multiplicities $a\le a'$. By
\autoref{vol:chain-meetings}, both meet the first component
$C_{T,1}$, once and transversely. Since
$(M_T^{-1})_{11}=\alpha_{T,1}$, \autoref{vol:numerical-intersections}
gives
\[
 \sum_{B\ne A}m_B(\widehat A\cdot\widehat B)
 \ge a'\alpha_{T,1}\ge a\alpha_{T,1},\qquad
 K_S\cdot\widehat A\ge-1+\beta_{T,1}.
\]
Equation \eqref{vol:transverse-second} gives
\begin{align*}
 (m+a)(P\cdot A)
 &\ge a\{m\alpha_{T,1}+n(\beta_{T,1}-1)\}\\
 &=a\{(m-n)\alpha_{T,1}-n/d_T\}\\
 &\ge a(m-2n)\alpha_{T,1}
 \ge\frac{a(m-2n)}{\lceil m/n\rceil+1}.
\end{align*}
Consequently
\[
 a(P\cdot A)\ge
 \frac{m-2n}{(\lceil m/n\rceil+1)(m+1)},
\]
again contrary to \eqref{vol:small-volume}.
\end{proof}

\Needspace{7\baselineskip}
\begin{proof}[Proof of \autoref{vol:effective-adjoint}]
Suppose $0<P^2<c(m,n)$, and let $A$ be a non-invariant component of
$D'$. By \autoref{vol:chain-meetings}, its intersections with the
chains are simple and lie on first components, so
$\widehat A^2+K_{\Hh}\cdot\widehat A=0$. Lemmas~\ref{vol:no-mixed-chains}
and \ref{vol:one-component-per-chain} together with
\autoref{vol:non-invariant-components} give
$\widehat A\cdot\widehat{A'}=0$ for every other component $A'$, hence
$P\cdot A=m_A\widehat A^2$. If $\widehat A^2>0$, then $\widehat A$ is
nef, having zero intersection with the chains, positive intersection
with $A$ and nonnegative intersection with every other curve. But then
$K_{\Hh}\cdot\widehat A=-\widehat A^2<0$ contradicts pseudo-effectivity
of $K_{\Hh}$. So $\widehat A^2\le0$, and nefness of $P$ forces
$P\cdot A=0$. Invariant components also have $P\cdot I=0$ by
\autoref{vol:invariant-components}, so
\eqref{vol:effective-sum} gives $P^2=0$, a contradiction. This proves
$\vol(D_X)\ge c(m,n)$.

Since $m/n\notin\ZZ$ and $m>5n$, we have $n\ge2$,
$\lceil m/n\rceil\ge6$, and
$m\ge n(\lceil m/n\rceil-1)+1$. Thus
\[
 m-3n\ge n(\lceil m/n\rceil-4)+1
 \ge2\lceil m/n\rceil-7
 \ge\frac{5(\lceil m/n\rceil+1)}7.
\]
The third term of \eqref{vol:constant} is therefore at least
$5/[14(m+1)]$. The same bound holds for the other three terms since
\[
 14(m+1)\ge5(m+2),\quad
 7n(m+1)\ge5(m+n+1),\quad
 m-4n\ge n+1\ge3.
\]
This proves \eqref{vol:main-bound}.
\end{proof}

\section{The volume of adjoint divisors}\label{anchor:section}

In this section we prove \autoref{main:volume}. Let $(X,\F)$ be a
foliated surface of adjoint general type with canonical singularities.
We use the notation of \autoref{nv:nonvanishing}. On the smooth
model $S$ constructed there, put
\[
 K=K_S,\qquad H=K_{\Hh},\qquad P=P_{13},\qquad
 H'=\Pi(H)=P-P_{12}.
\]
Recall that $P$ and $P_{12}$ are the nef parts of $K+13H$ and
$K+12H$, respectively, and that $H'$ is pseudo-effective.
By \eqref{nv:lift}, $P^2=\vol(K_X+13K_{\F})$. As we shall see
at the end of \autoref{anchor:sharp-proof}, it suffices to prove
$P^2\ge1/60$.
Suppose to the contrary that
\begin{equation}\label{anchor:too-small}
 0<V:=P^2<\frac1{60}.
\end{equation}
For a curve $C$ outside the chains we write $\widehat C=\Pi(C)$
as in \eqref{vol:numerical-pullback}.

\subsection{Intersections with the nef part}\label{anchor:contacts}

Since $H$ is pseudo-effective and $P$ is nef, for every
$D_{\ell}\in|K+\ell H|$ with $0\le\ell\le13$ we have
\begin{equation}\label{anchor:degree}
 0\le P\cdot D_{\ell}=V-(13-\ell)P\cdot H\le V.
\end{equation}
We first study the curves $C$ with $P\cdot C\le V$.

\begin{lemma}\label{anchor:small-curve}
Assume \eqref{anchor:too-small}. Let $C$ be an irreducible curve
outside the chains with $p=P\cdot C\le V$.
\begin{enumerate}
\item If $C$ is $\Hh$-invariant, then $p=0$ and every chain
meeting $C$ has determinant at most $13$.
\item If $C$ is not $\Hh$-invariant, then $p>0$ and
$\tang(\Hh,C)=0$. Each chain meeting $C$ meets it transversely
at one point on its first component. Moreover,
\[
 0\le\delta:=H'\cdot C=-\widehat C^2\le p .
\]
\end{enumerate}
\end{lemma}

\begin{proof}
Put $s_{T,i}=C\cdot C_{T,i}$ and
\[
 L=\sum_{T,i}\alpha_{T,i}s_{T,i},\qquad
 Q=\sum_{T,i,j}(M_T^{-1})_{ij}s_{T,i}s_{T,j}.
\]
By \autoref{vol:numerical-intersections} and the Hodge index theorem,
\begin{equation}\label{anchor:small-self}
 H'\cdot C=H\cdot C-L,\qquad
 \widehat C^2=C^2+Q\le\frac{p^2}{V}\le p.
\end{equation}
Since $q_T\le13$, we have
$(M_T^{-1})_{ii}\ge1/e_{T,i}\ge1/14$ as in
\eqref{vol:diagonal-bound}.

(i) Suppose that $C$ is invariant. If $C^2\ge0$, then
\eqref{anchor:small-self} and the above estimate imply $Q=0$.
Thus $C$ is disjoint from the chains and $p$ is an integer. On
the other hand, $p>0$ by the Hodge index theorem, a contradiction.

We may therefore assume $C^2<0$. We apply the adjunction formula
\eqref{vol:invariant-general} with $(m,n)=(13,1)$. The calculation
of $P\cdot C$ there only uses the intersections of $C$ with the
chains and the local indices of $\Hh$ along $C$. As in the proof
of \autoref{vol:invariant-components}, we have $p\ge1$ if the
geometric genus of $C$ is positive. If the total index away from
the chains is zero, then \eqref{vol:orbifold} gives $p\ge14/42$.
Both cases are impossible.

Thus the normalization of $C$ is rational and the total index
away from the chains is positive. The estimate following
\eqref{vol:orbifold} shows that $C$ meets at most two chains.
If it meets none, then $p$ is integral, hence zero. If it meets
one or two chains, the total index away from them is one.
For a single chain $T$ we have
\[
 p=2p_a(C)-C^2-2-\frac{14-q_T}{d_T}.
\]
A positive value is at least $1/14$. Indeed, for $d_T\le13$ this
follows from $d_Tp\in\ZZ$, and for $d_T\ge14$ from
$(14-q_T)/d_T\le13/14$. Hence $p=0$ and $d_T\mid14-q_T$.
For two chains we have
\[
 p=13+2p_a(C)-C^2-2-\frac{14-q_1}{d_1}-\frac{14-q_2}{d_2}.
\]
If either determinant is at least three, then
$p\ge12-13/2-13/3>1$. Otherwise both determinants are two
and $p$ is integral. This proves (i).

(ii) Suppose that $C$ is not invariant. By nefness of $P_{12}$,
$\delta=(P-P_{12})\cdot C\le p$. The tangency formula and
\eqref{anchor:small-self} give
\[
 0\le \tang(\Hh,C)+Q-L=\delta+\widehat C^2
 \le2p<\frac1{30}.
\]
Indeed, all the terms in $Q-L$ are nonnegative. For
$b=s_{T,i}>0$ the corresponding diagonal term is
\[
 (M_T^{-1})_{ii}b^2-\alpha_{T,i}b
 =(M_T^{-1})_{ii}b^2\left(1-\frac1{\mu_{T,i}b}\right).
\]
If $\mu_{T,i}b\ge2$, this term is at least $1/28$.
It follows that $i=b=1$ at every intersection, so $Q=L$.
The integer $\tang(\Hh,C)$ must also vanish. Hence
$\delta=-\widehat C^2$.

If $\delta<0$, then $\widehat C$ is nef. In fact it is effective,
orthogonal to the chains and has positive intersection with $C$.
This contradicts $H'\cdot\widehat C=\delta<0$. Thus
$0\le\delta\le p$. If $p=0$, then $\widehat C^2=0$, contrary to
the Hodge index theorem since $\widehat C$ is effective and nonzero.
\end{proof}

\begin{lemma}\label{anchor:isolated}
Assume \eqref{anchor:too-small}. Let $C$ be a component of
$D_{\ell}\in|K+\ell H|$, $0\le\ell\le13$, with multiplicity $a$
and $p=P\cdot C>0$. Then $C$ is a smooth rational curve meeting
exactly two chains. Let $d_1,d_2$ be their determinants and put
$\delta=H'\cdot C$. We have
\begin{align}
 D_{\ell}\cdot\widehat C&=-a\delta,\qquad
 p=(13-\ell-a)\delta,\qquad 1\le a\le12-\ell,
 \label{anchor:isolation}\\
 \frac1{d_1}+\frac1{d_2}&=(1+\ell+a)\delta\le13\delta .
 \label{anchor:contact}
\end{align}
\end{lemma}

\begin{proof}
By \eqref{anchor:degree}, $ap\le V$. In particular,
\autoref{anchor:small-curve} applies to every component of
$D_{\ell}$ outside the chains. Thus $C$ is not invariant and
$0\le\delta=-\widehat C^2\le p$. Write $D_{\ell}=aC+R$. Then
\[
 0\le R\cdot\widehat C=p-(13-\ell)\delta+a\delta
 \le p+a\delta\le2V<\frac1{14}.
\]
We claim that $R\cdot\widehat C=0$. Indeed, $\widehat C$ is
orthogonal to the chains. A component of $R$ outside the chains
meeting $C$ contributes at least one. If such a component meets a
chain $T$ which also meets $C$, its contribution is at least
$1/14$. For a non-invariant component this follows from
$(M_T^{-1})_{11}\ge1/14$, since both curves meet the first
component of $T$. For an invariant component we have $d_T\le13$
by \autoref{anchor:small-curve}(i) and
$(M_T^{-1})_{1i}=\xi_i/d_T\ge1/13$. This proves the claim.
It follows that $p=(13-\ell-a)\delta$. Since $p>0$ and
$0\le\delta\le p$, we have $\delta>0$ and $13-\ell-a\ge1$.
This proves \eqref{anchor:isolation}.

Let $c$ be the number of chains meeting $C$ and set
\[
 s=\sum_{T\cap C\ne\varnothing}\frac1{d_T},\qquad
 L=\sum_{T\cap C\ne\varnothing}\alpha_{T,1}.
\]
By \eqref{geo:discrepancy-coefficients}, $s\le L\le c-s$.
Since $\tang(\Hh,C)=0$, we have $-C^2=H\cdot C=L+\delta$.
By adjunction and \eqref{vol:pullback-surface},
\[
 K\cdot\widehat C
 =2p_a(C)-2-C^2+\sum_{T\cap C\ne\varnothing}\beta_{T,1}
 =2p_a(C)-2+\delta+c-s .
\]
On the other hand, $K\cdot\widehat C=-(\ell+a)\delta$ by
\eqref{anchor:isolation}. Hence
\[
 2p_a(C)+c-s=2-(1+\ell+a)\delta .
\]
The right hand side lies strictly between one and two since
$0<(1+\ell+a)\delta\le13V<1$. Thus $p_a(C)=0$ and $c\ge2$.
Moreover,
\[
 c-2<s+\delta\le H\cdot C\le c-s+\delta
       =2-(\ell+a)\delta<2.
\]
Since $H\cdot C$ is an integer, we have $H\cdot C=1$ and $c=2$.
Substituting $c=2$ gives
\eqref{anchor:contact}.
\end{proof}

\subsection{The effective adjoint divisor}\label{anchor:uniqueness}

By \autoref{main:nonvanishing} and \eqref{nv:lift}, there is an
effective divisor in $|K+jH|$ for some $j\in\{1,\ldots,10,12\}$.
We include the canonical system $|K|$ in the following argument.

\begin{lemma}\label{anchor:unique}
Under \eqref{anchor:too-small}, exactly one of the linear systems
$|K+\ell H|$, $0\le\ell\le13$, is nonempty. It consists of a
single divisor $D_j$ supported on the chains, and
$j\in\{1,\ldots,10,12\}$.
\end{lemma}

\begin{proof}
Suppose that $D_{\ell}\in|K+\ell H|$ and $D_m\in|K+mH|$ for
$0\le\ell<m\le13$. Then
\[
 0\le P\cdot D_{\ell}\le P\cdot D_m .
\]
The last intersection is positive. Otherwise
$(m-\ell)P\cdot H=P\cdot(D_m-D_{\ell})=0$, whence
$V=P\cdot D_m+(13-m)P\cdot H=0$.

Let $C$ be a component of $D_m$ with multiplicity $a$ and
$P\cdot C>0$. By \autoref{anchor:isolated},
\[
 D_{\ell}\cdot\widehat C
 =D_m\cdot\widehat C-(m-\ell)\delta=-(a+m-\ell)\delta<0 .
\]
Since $C\cdot\widehat C=-\delta$ and every other irreducible
curve has nonnegative intersection with $\widehat C$, the
multiplicity of $C$ in $D_{\ell}$ is at least $a+m-\ell$.
Summing over all such $C$ gives $P\cdot D_{\ell}>P\cdot D_m$,
a contradiction.

Thus $|K+jH|$ is the only nonempty system. In particular,
$|K|=\varnothing$, so $p_g(S)=0$ and $\chi=\chi(\OO_S)\le1$.
If $|K+jH|$ moves, a moving irreducible component $F$ of a
general member satisfies
\[
 K+13H-F=(13-j)H+(K+jH-F)
\]
with pseudo-effective right hand side. By \autoref{nv:moving},
$V\ge11/15$, a contradiction. Hence $h^0(S,K+jH)=1$.

We now apply the last row of \autoref{nv:weighted}. Since
$R_{\ell,0}\le2h^0(S,K+\ell H)$ for $1\le\ell\le12$, we have
\[
 -2w_j\le W_{\rm V}\le50\chi+56V-2\Delta .
\]
It follows from $28V<1$ and the integrality of $\Delta$ that
\begin{equation}\label{anchor:det-sum}
 \Delta=\sum_Td_T\le25+w_j .
\end{equation}
If $P\cdot D_j>0$, take a component $C$ of $D_j$ with
$p=P\cdot C>0$ and multiplicity $a$. As $1\le a\le12-j$,
we have $j\le11$. The choice of $j$ then gives $j\le10$.
By \eqref{anchor:isolation}--\eqref{anchor:contact},
\[
 V\ge ap=a(13-j-a)\delta
 \ge\frac{4(12-j)}{13(d_1+d_2)}
 \ge\frac{4(12-j)}{13(25+w_j)} .
\]
Here we used $a(13-j-a)\ge12-j$ and
$13\delta\ge1/d_1+1/d_2\ge4/(d_1+d_2)$.
For $j\le9$, the last expression is at least $12/(13\cdot50)$
since $w_j\le25$. For $j=10$ it is $8/(13\cdot29)$ since
$w_{10}=4$. Both numbers are greater than $1/60$, a contradiction.

Thus $P\cdot D_j=0$. Putting $Q=\Pi(D_j)$, we obtain
\[
 Q\equiv(13-j)P_{12}-(12-j)P,\qquad
 Q^2=Q\cdot D_j=(13-j)P_{12}\cdot D_j\ge0 .
\]
Since $P\cdot Q=0$, the Hodge index theorem gives $Q\equiv0$.
The projection of every irreducible curve outside the chains is
effective and nonzero. Hence $D_j$ is supported on the chains.
\end{proof}

\subsection{Proof of the lower bound}\label{anchor:sharp-proof}

\begin{proposition}\label{anchor:universal}
Let $(X,\F)$ be a foliated surface of adjoint general type with
canonical singularities. Then
\begin{equation}\label{anchor:13-1}
 \vol(K_X+13K_{\F})\ge\frac1{60}.
\end{equation}
\end{proposition}

\begin{proof}
Assume \eqref{anchor:too-small} and let $D_j$ be the divisor in
\autoref{anchor:unique}. Since $D_j$ is supported on the chains, $\Pi(K+jH)\equiv0$. Hence
\[
 P\equiv(13-j)H',\qquad H=H'+\sum_T A_T .
\]
In particular, $H'$ is nef and big and the latter equality gives
the Zariski decomposition of $H$. Put $x_T=\alpha_{T,1}$. Then
\begin{equation}\label{anchor:sharp-square}
 \frac{V}{(13-j)^2}=(H')^2=A+\sum_T x_T>0,
 \qquad A=H^2 .
\end{equation}

By negative definiteness, the coefficient of $C_{T,i}$ in $D_j$
is $j\alpha_{T,i}-\beta_{T,i}$. Since this is an integer and
$0\le\beta_{T,i}<1$, we have $D_j=\sum_T\lfloor jA_T\rfloor$.
It follows from \autoref{nv:canonical-RR}(i) and the proof of
\autoref{nv:comparison} that
\[
 1=h^0(S,K+jH)=R_{j,0}/2=\chi(S,K+jH-D_j)=\chi .
\]
For $0\le\ell\le13$, put
\[
 u_{\ell}=R_{\ell,0}/2,\qquad
 f_{\ell}=\sum_T\lfloor\ell x_T\rfloor .
\]
Here $u_0=\chi=1$ even though $p_g(S)=0$. For $1\le\ell\le13$,
we have $u_{\ell}=h^0(S,K+\ell H)$ by \autoref{nv:canonical-RR}(i). By
\autoref{anchor:unique}, the only nonzero terms are $u_0=u_j=1$.
Taking second differences in \eqref{nv:two-variable-RR}, we obtain
\begin{equation}\label{anchor:second-difference}
 u_{\ell+1}-2u_{\ell}+u_{\ell-1}
 =A+f_{\ell+1}-f_{\ell}\qquad(1\le\ell\le12).
\end{equation}

Since $jx_T-\beta_{T,1}=\lfloor jx_T\rfloor$ and
$\beta_{T,1}=1-x_T-1/d_T$, we have
\[
 (j+1)x_T=\lfloor jx_T\rfloor+1-\frac1{d_T}.
\]
Thus $f_{j+1}=f_j$. For $j\le10$, we also see that
$f_{j+2}-f_{j+1}$ is the number of chains, since $1/d_T\le x_T<1$.
Taking $\ell=j$ in \eqref{anchor:second-difference} gives $A=-1$
if $j=1$ and $A=-2$ otherwise.

Suppose first that $j\le10$. Taking $\ell=j+1$ in
\eqref{anchor:second-difference}, we see that there are $1-A$
chains. If $j=1$, there are two chains and $2x_T=1-1/d_T$ for
each of them. This contradicts \eqref{anchor:sharp-square}.

If $2\le j\le10$, there are three chains. Since $u_1=0$,
$A+B=-2$ and hence $B=H\cdot K=0$. It follows that
\[
 1=u_j-u_{j-1}=\frac12\bigl((2j-1)A+B\bigr)+f_j,
 \qquad f_j=2j .
\]
Summing the equalities for $(j+1)x_T$ over the three chains gives
\[
 0<(j+1)(H')^2=1-\sum_T\frac1{d_T}.
\]
The right hand side is at least $1/42$ by the estimate following
\eqref{vol:orbifold}. Therefore
\[
 V\ge\frac{(13-j)^2}{42(j+1)}
 \ge\frac9{42\cdot11}>\frac1{60},
\]
a contradiction.

It remains to consider $j=12$. In this case $A=-2$, $B=0$ and
$u_1=\cdots=u_{11}=0$. Taking first differences, we get
$f_{\ell}=2\ell-1$ for $2\le\ell\le11$. By \autoref{ps:floor},
three of the $x_T$ are at least $3/5$, $2/3$ and $3/4$,
respectively. Hence
\[
 V=(H')^2\ge-2+\frac35+\frac23+\frac34=\frac1{60},
\]
again a contradiction.
\end{proof}

\begin{proof}[Proof of \autoref{main:volume}]
Let $a>12b>0$. We have
\[
 aK_{\F}+bK_X=(a-12b)K_{\F}+b(12K_{\F}+K_X).
\]
By \autoref{ext:psef} and \autoref{main:threshold}, both
$K_{\F}$ and $12K_{\F}+K_X$ are pseudo-effective. Put
$\lambda=\min\{b,a-12b\}$. Then
$aK_{\F}+bK_X-\lambda(13K_{\F}+K_X)$ is pseudo-effective.
By \autoref{anchor:universal},
\begin{equation}\label{anchor:universal-volume}
 \vol(aK_{\F}+bK_X)\ge\lambda^2\vol(13K_{\F}+K_X)
 \ge\frac{\min\{b,a-12b\}^2}{60}.
\end{equation}
Taking $a=1$ and $b=t$ gives the desired inequality.
Equality holds for the example in \autoref{ex:boundary} whenever
$1/13\le t<1/12$.
\end{proof}

\subsection{Irrational ruled surfaces}

For irrational ruled surfaces, the lower bound in \cite{Manuscript}
gives a stronger estimate. We first recall the relation between
the vanishing of $H^0(X,K_{\F})$ and the Albanese map.

\begin{lemma}\label{criterion:albanese}
Let $\F$ be a canonical foliation of adjoint general type on a smooth
projective surface $X$. If $h^0(X,K_{\F})=0$, then $\chi(\OO_X)>0$.
\end{lemma}
\begin{proof}
Suppose to the contrary that $\chi(\OO_X)\le0$.
Since $\chi(\OO_X)=1-q(X)+p_g(X)$, we have $q(X)>0$.
Restricting a holomorphic one-form to $T_{\F}$ gives a section of
$K_{\F}$ \cite[p.~578]{Brunella1997}, which is zero by assumption.
Thus the Albanese map has
generic rank one, and its Stein factorization is a morphism
$f:X\to B$ with connected fibers and $g(B)\ge1$ inducing $\F$.
Saturating the differential of $f$ gives
\[
 K_X-K_{\F}=f^*K_B+R_f,
\]
where $R_f$ is the effective divisorial ramification. Choose an
effective canonical divisor on $B$. Choose $a,b\in\QQ_{>0}$ such that
$aK_{\F}+bK_X$ is big. Then
\[
 (a+b)K_X=(aK_{\F}+bK_X)+a(f^*K_B+R_f)
\]
is big. On the minimal model $X_{\min}$, the
Bogomolov--Miyaoka--Yau inequality \cite{BHPV2004} gives the contradiction
\[
 0<K_{X_{\min}}^2\le9\chi(\OO_{X_{\min}})
   =9\chi(\OO_X)\le0.
\]
\end{proof}

\begin{lemma}\label{anchor:albanese}
If $\chi(\OO_X)\le0$ and $K_{\F}$ is big, then
$h^0(X,K_{\F})>0$ and
$\vol(K_{\F})\ge1/6$.
\end{lemma}
\begin{proof}
\autoref{criterion:albanese} gives $h^0(X,K_{\F})>0$.
The volume inequality follows from \cite[Theorem~1.1]{Manuscript}
on a reduced resolution and \eqref{geo:birational-transfer}.
\end{proof}

On an irrational ruled surface, the classification of Pereira--Svaldi
\cite{PS2019} shows that $K_{\F}$ is big.

\begin{lemma}\label{anchor:irrational-ruled}
\label{anchor:irrational-ruled-volume}
Let $X$ be a smooth projective complex irrational ruled surface,
and let $\F$ be a rank-one foliation of adjoint general type on $X$
with canonical singularities. Then $K_{\F}$ is big and
\[
 \vol(K_{\F})\ge\frac16.
\]
Moreover, for every real $0<t<1/12$,
\[
 \vol(K_{\F}+tK_X)\ge\frac{(1-12t)^2}{6}.
\]
\end{lemma}
\begin{proof}
The hypothesis implies that the adjoint dimension of $\F$ is two.
Since $\chi(\OO_X)\le0$, \autoref{criterion:albanese}
gives $h^0(X,K_{\F})>0$. If $K_{\F}$ were not big, its Kodaira
dimension would therefore be zero or one. The classification of
\cite[Table~1, Theorems~2.18--2.19 and Propositions~6.3--6.4]{PS2019}
excludes Kodaira dimension zero in adjoint dimension two. In
Kodaira dimension one it gives two transverse isotrivial fibrations,
both with general fiber of genus at least two. Thus $X$ is
birational to a diagonal quotient
\[
 (C_1\times C_2)/G,\qquad g(C_1),g(C_2)\ge2,
\]
with faithful actions on both curves.

Quotient singularities are rational, so
\[
 q(X)=g(C_1/G)+g(C_2/G)>0.
\]
One quotient curve, say $B=C_1/G$, consequently has positive genus.
Since a general point of $C_1$ has trivial stabilizer, the
projection to $B$ has connected general fiber isomorphic to $C_2$.
On a smooth resolution, this fibration factors through the
irrational ruling since every rational fiber maps to a point of $B$. Connectedness of the fibers forces the induced map
between the base curves to have degree one. The general fiber
would therefore be rational, contrary to $g(C_2)\ge2$.

Since $\chi(\OO_X)\le0$ and $K_{\F}$ is big,
\autoref{anchor:albanese} gives $\vol(K_{\F})\ge1/6$.
For $0<t<1/12$, write
\[
 K_{\F}+tK_X=(1-12t)K_{\F}+t(12K_{\F}+K_X).
\]
The second summand is pseudo-effective by
\autoref{ext:chambers}. So we have
\[
 \vol(K_{\F}+tK_X)
 \ge(1-12t)^2\vol(K_{\F})
 \ge\frac{(1-12t)^2}{6}.
\]
\end{proof}

\subsection{Effective divisors on the boundary of the big cone}

We conclude this section with an estimate for rational surfaces.
Suppose that an effective adjoint divisor lies on the boundary of
the big cone. Its coefficients along the chains give a divisibility
condition on their determinants.

\begin{proposition}\label{anchor:boundary}
Suppose $X$ is rational and the integral divisor
$E=mK_{\F}+nK_X$ is effective and not big, where $m,n>0$,
$m>5n$, and $m/n\notin\ZZ$. Put
\[
 L=\lcm \{m,m-n,\ldots,m-(\lceil m/n\rceil-1)n\}.
\]
For every real $s>m/n$,
\begin{equation}\label{anchor:boundary-bound}
 \vol(sK_{\F}+K_X)
 \ge\frac{n\min\{s-m/n,\lceil m/n\rceil-m/n\}^{2}}{\gcd(m,n)L}.
\end{equation}
\end{proposition}
\begin{proof}
Pass to a reduced resolution by \eqref{geo:birational-transfer}.
The divisor $(m/n)K_{\F}+K_X=E/n$ is effective, while
$sK_{\F}+K_X$ is big for sufficiently large $s$ by
\autoref{ext:chambers}. Convexity of the big cone and
pseudo-effectivity of $K_{\F}$ show that $sK_{\F}+K_X$ is big for all
$s>m/n$. \autoref{geo:integer-walls} applies on the interval
$(m/n,\lceil m/n\rceil)$ since it contains no integer. Thus the support
of the negative part is constant, and we may use the same smooth
rational surface $S$ and morphism $\rho\colon X\to S$ throughout. Let $\Hh$ be the
induced foliation and $sK_{\Hh}+K_S=P_s+N_s$ the Zariski decomposition. In the notation
of \autoref{geo:chain-parameters}, on each chain $T$ in the negative part,
\[
 (N_s)_T=\sum_j(s\alpha_{T,j}-\beta_{T,j})C_{T,j}
          =(s-q_T+1)\sum_j\alpha_{T,j}C_{T,j}+J_T.
\]
As $s$ tends to $m/n$, the limit of $P_s$ is nef and orthogonal
to the chains. Since $q_T-1\le m/n$ and $m/n\notin\ZZ$, we have
$q_T-1<m/n$. Thus all the coefficients of $N_s$ stay positive
in the limit, and the formulas above give the Zariski decomposition
at $m/n$ as well. Pushing forward $E$ gives an effective integral divisor
\[
 E_S\sim mK_{\Hh}+nK_S=n(P_{m/n}+N_{m/n}).
\]

We claim that $P_{m/n}\equiv0$. Otherwise $P_{m/n}$ is a nonzero nef
rational class with $P_{m/n}^2=0$, because $E$ is not big. For $s>m/n$,
a big divisor has positive intersection with $P_{m/n}$, so
\[
\begin{aligned}
 0&<(sK_{\Hh}+K_S)\cdot P_{m/n}
    =\left(s-\frac mn\right)K_{\Hh}\cdot P_{m/n},\\
 K_S\cdot P_{m/n}&=-\frac mn K_{\Hh}\cdot P_{m/n}<0.
\end{aligned}
\]
By \cite[Lemma~3.1]{LT2013}, an integral multiple of $P_{m/n}$ is
base point free. As $P_{m/n}\not\equiv0$ and $P_{m/n}^2=0$, its linear
system followed by Stein factorization gives a fibration whose general
fiber $F$ is numerically proportional to $P_{m/n}$. Since
$K_S\cdot F<0$, adjunction shows that $F$ is a smooth rational curve
with $K_S\cdot F=-2$. Also $P_{m/n}\cdot C_j=0$ for every chain
component, so
\[
 0=(mK_{\Hh}+nK_S)\cdot F=m(K_{\Hh}\cdot F)-2n.
\]
The positive number $K_{\Hh}\cdot F$ is an integer, so $m/n\le2$,
contrary to $m/n>5$. This proves the claim.

Let $\nu:S\to Y$ be the contraction of these chains, as in the proof of
\autoref{geo:chain-model}. Since $P_{m/n}\equiv0$, the effective
divisor $\nu_*E_S$ is numerically trivial, hence zero, so $E_S$ is
supported on the chains. Their negative definite matrices determine
its coefficients uniquely, whence $E_S=nN_{m/n}$, and the last
coefficient on a chain $T$ is the positive integer
$(m-n(q_T-1))/d_T$. It follows that
\begin{equation}\label{anchor:determinant-divisibility}
 d_T\mid m-n(q_T-1),\qquad 1\le q_T\le \lceil m/n\rceil,
 \qquad d_T\mid L.
\end{equation}

Set $P=K_{\Hh}-\sum_T\sum_j\alpha_{T,j}C_{T,j}$. The displayed formula
for $N_s$ gives $P_s=P_{m/n}+(s-m/n)P$. Since $P_{m/n}\equiv0$,
we have $P_s\equiv(s-m/n)P$ for
$m/n<s<\lceil m/n\rceil$. So $P$ is nef and big with $P\cdot C_j=0$
on all chain components, and $LP$ is integral by
\eqref{anchor:determinant-divisibility}. Hence
$LP^2=(LP)\cdot K_{\Hh}\in\ZZ_{>0}$. Since
$P\cdot K_S=-(m/n)P^2$, integrality of $(LP)\cdot K_S=-(m/n)LP^2$
gives $n/\gcd(m,n)\mid LP^2$. Thus $P^2\ge n/(\gcd(m,n)L)$, and for
$m/n<s<\lceil m/n\rceil$
\[
 \vol(sK_{\F}+K_X)=P_s^2\ge\frac{n(s-m/n)^2}{\gcd(m,n)L}.
\]
Continuity of volume gives the same bound at $s=\lceil m/n\rceil$, and
for larger $s$ we add the pseudo-effective divisor
$(s-\lceil m/n\rceil)K_{\F}$ and use monotonicity. This proves
\eqref{anchor:boundary-bound}.
\end{proof}

\section{An example on a rational surface}\label{sharp:section}

In this section we construct a foliated surface of general type
which realizes equality in \autoref{main:threshold} and
\autoref{main:volume}. We also show that $12$ is the least positive
integer $j$ for which $|K_S+jK_{\F}|$ is nonempty on this surface.

\begin{proposition}\label{ex:boundary}
There exists a reduced foliated surface $(S,\F)$ of general type
with $S$ rational such that, for any $t\ge0$,
\[
 K_{\F}+tK_S\text{ is pseudo-effective}
 \quad\Longleftrightarrow\quad t\le\frac1{12}.
\]
Moreover,
\[
 \vol(K_{\F}+tK_S)=\frac{(1-12t)^2}{60}
 \qquad\text{for }0\le t\le\frac1{12}.
\]
In particular, $\tau(S,\F)=1/12$ and $\vol(K_S+13K_{\F})=1/60$.
\end{proposition}

\begin{proof}
Let $\F_0$ be the foliation on $\PP^2$ defined on the affine
chart $Z=1$ by the vector field
\[
 v=x(1-2x+y)\frac{\partial}{\partial x}
     +y(3-x-y)\frac{\partial}{\partial y}.
\]
Its homogeneous one-form is
\[
 \Omega=ZY(3Z-X-Y)\,dX-ZX(Z-2X+Y)\,dY
        +XY(-X+2Y-2Z)\,dZ.
\]
The coefficients are relatively prime and satisfy the Euler relation,
so this is a saturated degree-two foliation with canonical bundle
$\OO_{\PP^2}(1)$, and the coordinate lines are invariant. Its
nonreduced singularities are $O=[0:0:1]$, $U=[1:0:0]$ and $W=[0:1:0]$,
with eigenvalue ratios $1:3$, $1:2$ and $1:2$ in affine coordinates at
the vertices. The other singularities are $(0,3)$, $(1/2,0)$,
$[2:1:0]$ and $(4/3,5/3)$. The first three have eigenvalues of
opposite signs, and the last has eigenvalues $(-13\pm\sqrt{-71})/6$.

At each vertex the two transverse invariant branches exclude a nonzero
resonant term. A point with weights $(1,r)$ is reduced by successive
blow-ups with weights $(1,r-1),\ldots,(1,1)$ followed by the radial
blow-up, where the first $r-1$ discrepancies are zero and the last is
$-1$ \cite[Lemma~4.7 and the proof of Corollary~4.10]{PS2019}. So the
reduced model $\pi\colon (S,\F)\to(\PP^2,\F_0)$ is obtained by
three blow-ups over $O$ along $Y=0$,
two over $U$ along $Z=0$, and two over $W$ along $X=0$. Let $H$ be the
pullback of a line and $e_{V,j}$ the total transform of the $j$-th
exceptional curve over $V\in\{O,U,W\}$. Then
\[
 K_{\F}\sim H-e_{O,3}-e_{U,2}-e_{W,2},\qquad
 K_S\sim-3H+\sum_{V,j}e_{V,j}.
\]
The exceptional curves other than the last one over each vertex,
and the strict transforms of the coordinate lines, have classes
\[
\begin{aligned}
 C_{O,1}&=e_{O,1}-e_{O,2},&C_{O,2}&=e_{O,2}-e_{O,3},\\
 C_U&=e_{U,1}-e_{U,2},&C_W&=e_{W,1}-e_{W,2},\\
 L_X&=H-e_{O,1}-e_{W,1}-e_{W,2},\\
 L_Y&=H-e_{O,1}-e_{O,2}-e_{O,3}-e_{U,1},\\
 L_Z&=H-e_{U,1}-e_{U,2}-e_{W,1}.
\end{aligned}
\]
Hence $C_{O,2}+C_{O,1}+L_X$, $C_U+L_Y$ and $C_W+L_Z$ are
disjoint $\F$-chains of types $[-2,-2,-2]$, $[-2,-3]$ and
$[-2,-2]$. Set
\[
 N=\frac12C_{O,1}+\frac34C_{O,2}+\frac35C_U+\frac23C_W
   +\frac14L_X+\frac15L_Y+\frac13L_Z,
\]
and $P=K_{\F}-N$. The chain equations give $P\cdot C=0$ for every
component $C$ of $N$, and
\[
 P\equiv\frac16C_{O,1}+\frac14C_{O,2}+\frac1{15}C_U
       +\frac1{12}L_X+\frac2{15}L_Y+\frac13e_{O,3}.
\]
This representative is effective, and its intersection with each
displayed component vanishes except $P\cdot e_{O,3}=1/20$, so $P$ is
nef and $K_{\F}=P+N$ is the Zariski decomposition. A computation in
the total-transform basis gives $P^2=1/60$ and $P\cdot K_S=-1/5$. The
same classes show that the effective divisor
\[
 E=6C_{O,1}+9C_{O,2}+7C_U+8C_W+3L_X+2L_Y+4L_Z
\]
is supported on $N$ and satisfies $E\sim12K_{\F}+K_S$. Hence for
$0\le t\le1/12$,
\[
 K_{\F}+tK_S\sim_{\RR}
 (1-12t)P+\bigl((1-12t)N+tE\bigr)
\]
is the Zariski decomposition, and the volume formula follows. For $t>1/12$,
\[
 P\cdot(K_{\F}+tK_S)=\frac{1-12t}{60}<0,
\]
so $K_{\F}+tK_S$ is not pseudo-effective, as $P$ is nef.
\end{proof}

\begin{corollary}\label{ex:sharp-nonvanishing}
On the surface of \autoref{ex:boundary}, for integers $a,b$ with $b>0$,
\[
 H^0(S,aK_{\F}+bK_S)\ne0\quad\Longrightarrow\quad a\ge12b .
\]
Moreover $h^0(S,12K_{\F}+K_S)=1$.
\end{corollary}
\begin{proof}
The nef divisor $P$ in the proof of \autoref{ex:boundary} has
$P\cdot(aK_{\F}+bK_S)=(a-12b)/60$. This gives the implication.
The divisor $E$ constructed there is effective with negative definite
support, so its Zariski decomposition has zero positive part and
$|E|$ consists of $E$ alone.
\end{proof}

\end{document}